\documentclass[reqno,11pt]{amsart}

\usepackage[a4paper,margin=1in]{geometry}

\usepackage{appendix}
\usepackage{bbm}
\usepackage{booktabs}
\usepackage{xparse}
\usepackage{sidecap}
\usepackage{float}
\usepackage{enumerate,mdwlist}
\usepackage{epsfig}
\usepackage{latexsym}
\usepackage{mleftright}
\usepackage{upgreek}

\usepackage[dvipsnames]{color}

\usepackage[bbgreekl]{mathbbol}
\usepackage{bm}

\usepackage{mathtools}
\usepackage{amssymb}
\usepackage{amsfonts}
\usepackage{amsthm}
\usepackage{aliascnt}
\usepackage{mathrsfs}
\usepackage{enumerate}
\usepackage{amscd}
\usepackage{array}
\usepackage{empheq}
\usepackage{physics}

\usepackage{subcaption}
\usepackage{tikz,tikz-cd}
\usepackage{tkz-euclide}
\usetikzlibrary{matrix}
\usepackage{smartdiagram}
\usepackage{graphicx}
\usepackage{longtable}
\usepackage{multirow}

\usepackage{etoolbox}
\usepackage[export]{adjustbox}

\numberwithin{equation}{section}

\usepackage{hyperref} 
\hypersetup{
	colorlinks = true,
	linkcolor = blue,
	anchorcolor = blue,
	citecolor = blue,
	filecolor = blue,
	urlcolor = blue
}
\usepackage[utf8]{inputenc}
\usepackage{url}
\usepackage[backend=biber,style=alphabetic,maxnames=99,minnames=99]{biblatex}
\usepackage[capitalize,noabbrev,nameinlink]{cleveref}

\renewbibmacro{in:}{%
	\ifentrytype{article}
	{}
	{\printtext{\bibstring{in}\intitlepunct}}}

\makeatletter
\patchcmd\maketitle
{\uppercasenonmath\shorttitle}
{}
{}{}
\patchcmd\maketitle
{\@nx\MakeUppercase{\the\toks@}}
{\the\toks@}
{}{}
\patchcmd\@settitle
{\uppercasenonmath\@title}
{}
{}{}
\patchcmd\@setauthors
{\MakeUppercase{\authors}}
{\authors}
{}{}
\makeatother

\crefname{theorem}{Theorem}{Theorems}
\crefname{definition}{Definition}{Definitions}
\crefname{fact}{Fact}{Facts}
\crefname{proposition}{Proposition}{Propositions}
\crefname{lemma}{Lemma}{Lemmas}
\crefname{corolary}{Corolary}{Corolaries}
\crefname{assumption}{Assumption}{Assumptions}
\crefname{claim}{Claim}{Claims}
\crefname{result}{Result}{Results}
\crefname{problem}{Problem}{Problems}
\crefname{remark}{Remark}{Remarks}
\crefname{example}{Example}{Examples}
\crefname{corollary}{Corollary}{Corollaries}
\crefname{subsubsection}{Subsubsection}{Subsubsections}
\crefname{subsection}{Subsection}{Subsections}
\crefname{section}{Section}{Sections}

\newcommand{\bbR}{\mathbb{R}}

\newcommand{\bbN}{\mathbb{N}}
\newcommand{\bbT}{\mathbb{T}}
\newcommand{\bbZ}{\mathbb{Z}}

\newcommand{\calP}{\mathcal{P}}

\newcommand{\calG}{\mathcal{G}}

\newcommand{\calS}{\mathcal{S}}

\newcommand{\calD}{\mathcal{D}}

\newcommand{\calA}{\mathcal{A}}

\newcommand{\calW}{\mathcal{W}}

\newcommand{\frakm}{\mathfrak{m}}
\newcommand{\scrB}{\mathscr{B}}
\newcommand{\scrJ}{\mathscr{J}_{\Omega}}

\newcommand{\sfd}{\mathsf{d}}

\newcommand{\Vol}{\operatorname{vol}}
\newcommand{\Isom}{\operatorname{Isom}}

\newcommand{\Id}{\operatorname{Id}}
\newcommand{\Supp}{\operatorname{supp}}
\newcommand{\barmu}{\bar{\mu}}
\newcommand{\Lift}{\operatorname{Lift}}
\newcommand{\OptLift}{\operatorname{OptLift}}
\newcommand{\Graph}{\operatorname{Graph}}

\newcommand{\BarCtr}{\operatorname{BarCtr}}

\newcommand{\OptAlg}{\operatorname{OptAlg}}
\newcommand{\Proj}{\operatorname{proj}}

\theoremstyle{plain}
\newtheorem{theorem}{Theorem}[section]

\newaliascnt{proposition}{theorem}
\newtheorem{proposition}[proposition]{Proposition}
\aliascntresetthe{proposition}

\newaliascnt{lemma}{theorem}
\newtheorem{lemma}[lemma]{Lemma}
\aliascntresetthe{lemma}

\newaliascnt{corollary}{theorem}
\newtheorem{corollary}[corollary]{Corollary}
\aliascntresetthe{corollary}

\newaliascnt{claim}{theorem}

\aliascntresetthe{claim}

\theoremstyle{definition}
\newaliascnt{definition}{theorem}
\newtheorem{definition}[definition]{Definition}
\aliascntresetthe{definition}

\newaliascnt{problem}{theorem}

\aliascntresetthe{problem}

\theoremstyle{remark}

\newaliascnt{remark}{theorem}
\newtheorem{remark}[remark]{Remark}
\aliascntresetthe{remark}

\newaliascnt{example}{theorem}
\newtheorem{example}[example]{Example}
\aliascntresetthe{example}

\begin{document}
	
	\title[Wasserstein shape barycenter]{Quotient Wasserstein Barycenters: Existence, Consistency, and Joint Optimization Formulation}
	
	\author[Z.-H. Cheng]{Zhuohao Cheng}
	
	\address{Graduate School of Mathematics \endgraf
		Nagoya University \endgraf
		464-8602, Chikusa, Nagoya, Aichi, Japan}
	
	\email{cheng.zhuohao.y3@s.mail.nagoya-u.ac.jp}
	
	\begin{abstract}
		Let $(X,\sfd)$ be a proper metric space and let $\calG$ be a closed subgroup of its isometry group.
		We study quotient Wasserstein barycenters, defined as Fr\'echet means on the quotient of $\calP_2(X)$ by the pushforward action of $\calG$.
		This notion is viewed as a combination of the classical Wasserstein barycenter and Wasserstein alignment due to Pal, Sen, and Wong 2026
		We establish the existence of quotient Wasserstein barycenters for arbitrary probability laws with finite second moment, with giving a simple instance having non-unique quotient barycenters.
		We also establish the consistency of quotient Wasserstein barycenters under quadratic Wasserstein convergence of the underlying laws.
		We develop an equivalent joint optimization formulation that combines Wasserstein alignment and barycenter computation.
		By characterizing the joint minimizers, we show that every representative of a quotient barycenter is a classical Wasserstein barycenter of a suitably aligned lift.
		As an application, we prove that, on a complete connected Riemannian manifold with Ricci curvature bounded below, every quotient barycenter is absolutely continuous whenever the underlying law assigns positive mass to orbits of absolutely continuous measures.
		In the compact case, we further extend the Kim--Pass density estimate to quotient barycenters under a common density bound on a set of orbits of positive mass.
	\end{abstract}
	
	\keywords{Wasserstein barycenter, Wasserstein shape space, quotient Fr\'echet mean, Wasserstein alignment, absolute continuity}
	
	\maketitle
	
	\section{Introduction}\label{section_introduction}
	
	How should one average probability measures when each is observed only up to an isometry?
	An arbitrary choice of representatives can change the outcome even for two point masses.
	Consider $\delta_x$ and $\delta_{-x}$ with equal weights in $\bbR^2$, where $x\ne 0$.
	Their Wasserstein barycenter is $\delta_0$.
	However, if we identify measures that differ by a rotation about the origin, the two observations represent the same shape.
	Their mean in the quotient is therefore $[\delta_x]$, which is distinct from $[\delta_0]$.
	From the perspective of the Wasserstein alignment problem studied by Pal, Sen, and Wong \cite{Pal2026}, finding a barycenter in the quotient amounts to simultaneously aligning the observations and determining their Wasserstein barycenter.
	This leads to the following question.
	\emph{Can every representative of a quotient barycenter be realized as a classical Wasserstein barycenter by suitably aligning the observations?}
	
	In this paper, we study the quotient Wasserstein barycenter problem.
	Let $(X,\sfd)$ be a proper metric space and let $\calG$ be a closed subgroup of $\Isom(X,\sfd)$, endowed with the compact-open topology.
	For precise definitions and notation, see \cref{section_preliminaries} below.
	Each $f\in\calG$ acts isometrically on $(\calP_2(X),W_2)$ by pushforward, $\mu\mapsto f_{\#}\mu$.
	We denote the induced group by $\calG_{\#}$ and write
	\[
	\calS_2(X):=\calP_2(X)/\calG_{\#},
	\qquad q\colon\calP_2(X)\longrightarrow\calS_2(X),
	\qquad q(\mu)=[\mu].
	\]
	Following the terminology of Lessel \cite{Lessel2018,Lessel2025}, we call $\calS_2(X)$ the \emph{Wasserstein shape space}.
	Its quotient distance is given by
	\begin{equation}\label{equation_Wasserstein_alignment_problem}
		\calD_2([\mu],[\nu])
		:=W_2^{\calG}([\mu],[\nu])
		=\inf_{f\in\calG} W_2(\mu,f_{\#}\nu).
	\end{equation}
	Here a single isometry acts on the whole measure $\nu$.
	Thus, the relative positions of points within an observation are preserved when it is aligned with $\mu$.
	
	Given $\Omega\in\calP_2(\calS_2(X))$, we call any minimizer of the Fr\'echet functional
	\[
	F_{\Omega}([\mu])
	:=\int_{\calS_2(X)}\calD_2([\mu],[\nu])^2\,d\Omega([\nu])
	\]
	a \emph{Wasserstein orbit barycenter} of $\Omega$.
	For a finitely supported law $\Omega=\sum_{i=1}^N\lambda_i\delta_{[\nu_i]}$, the problem takes the form
	\[
	\inf_{\mu\in\calP_2(X),\,f_1,\ldots,f_N\in\calG}
	\sum_{i=1}^N\lambda_i W_2(\mu,(f_i)_{\#}\nu_i)^2.
	\]
	For fixed isometries, this is a classical Wasserstein barycenter problem.
	For fixed $\mu$, the problem reduces to $N$ independent Wasserstein alignment problems in the sense of \cite{Pal2026}, with $\mu$ as their common target measure.
	The quotient Wasserstein barycenter problem thus combines alignment and barycenter computation into a single optimization problem in which both the transformations and the common target measure are determined jointly.
	For a general law $\Omega$, the analogous choice of representatives must be measurable and must yield a law with finite second moment on $\calP_2(X)$.
	
	Wasserstein barycenters and quotient Fr\'echet means have been widely studied.
	Agueh and Carlier \cite{Aguehl2011} developed the theory of Wasserstein barycenters for finitely many probability measures on Euclidean space and established its connection with multi-marginal optimal transport, building on foundational work on displacement convexity and geometric barycenters \cite{McCann1997,McCann2001,Carlier2010}.
	For the Riemannian setting and further connections with multi-marginal optimal transport, see \cite{Kim2015,Kim2017,Pass2011,Pass2013,Pass2014}.
	Le Gouic and Loubes \cite{LeGouic2017} studied the existence and consistency of Wasserstein barycenters for general laws on Wasserstein space.
	For further developments, see \cite{LeGouic2023}.
	Kim and Pass \cite{Kim2017} established regularity results for barycenters on compact Riemannian manifolds, including an explicit density bound.
	Ma \cite{Ma2026} proved absolute continuity on complete Riemannian manifolds with Ricci curvature bounded below.
	For a broader metric measure perspective on Wasserstein barycenters, see \cite{Han2025,Han2026}.
	
	The dependence of a mean on the choice of representatives is a central issue in statistical shape analysis and template estimation \cite{Huckemann2012,Devilliers2017}.
	In particular, \cite{Huckemann2012} also consider the lift of the quotient mean induced by a compact Lie group, which can be seen as a relevant study in finite-dimensional smooth setting for geometric barycenters.
	The geometry of Wasserstein shape spaces is studied in \cite{Lessel2018,Lessel2025}.
	The minimization in \eqref{equation_Wasserstein_alignment_problem} is a special case of the Wasserstein alignment problem considered by Pal, Sen, and Wong \cite{Pal2026}.
	A related problem concerns optimal transport between measures belonging to the same group orbit \cite{Taskesen2025}.
	For finite families, Adamo et al.~\cite{Adamo2025} study Procrustes--Wasserstein barycenters of point clouds, and Meugang Toukam \cite{Toukam2026} relates such barycenters to invariant multi-marginal optimal transport.
	Here we allow arbitrary probability laws on Wasserstein shape space with finite second moment and investigate how the choice of representatives affects the full set of barycenters.
	
	Our first contribution is the existence and consistency of the quotient Wasserstein barycenter.
	We prove that every $\Omega\in\calP_2(\calS_2(X))$ admits an orbit barycenter (\cref{theorem_existence_of_orbit_barycenter}).
	The compactness argument takes place on $X$.
	By aligning representatives of a minimizing sequence with a fixed Dirac mass $\delta_o$, we obtain a uniform bound on their second moments about $o$.
	Properness of $X$ then gives tightness of these representatives.
	We also prove consistency (\cref{theorem_consistency_of_orbit_barycenter}).
	Write $\calW_2$ for the quadratic Wasserstein distance induced by $\calD_2$ on $\calP_2(\calS_2(X))$.
	If $\calW_2(\Omega_n,\Omega)\to 0$ and $[\barmu_n]$ is an orbit barycenter of $\Omega_n$ for each $n$, then every $\calD_2$-limit point of $([\barmu_n])$ is an orbit barycenter of $\Omega$.
	
	Based on the existence and consistency results, we give a lift framework to study the quotient Wasserstein barycenter problem in detail.
	To answer the question posed at the outset, we encode the choice of representatives by a probability law $Q$ on $\calP_2(X)$.
	We write
	\[
	\Lift\Omega
	:=\{Q\in\calP_2(\calP_2(X)) : q_{\#}Q=\Omega\}
	\]
	for the set of lifts of $\Omega$ with finite second moment. For $Q\in\Lift\Omega$, let
	\[
	\scrJ(\mu,Q)
	:=\int_{\calP_2(X)}W_2(\mu,\nu)^2\,dQ(\nu).
	\]
	For each fixed $\mu\in\calP_2(X)$, we prove that
	\[
	F_{\Omega}([\mu])=\min_{Q\in\Lift\Omega}\scrJ(\mu,Q).
	\]
	Indeed, every lift gives an upper bound on $F_{\Omega}([\mu])$.
	Equality holds precisely when $W_2(\mu,\nu)=\calD_2([\mu],[\nu])$ for $Q$-almost every $\nu$.
	We construct such a lift by selecting an optimally aligned representative of each orbit in a Borel measurable way. Since $F_{\Omega}([\mu])<\infty$, the resulting law has finite second moment about $\mu$ in Wasserstein space. The characterization also allows a lift to distribute mass among several equally well-aligned representatives of the same orbit.
	
	Minimizing over $\mu$ now gives
	\[
	\min_{[\mu]\in\calS_2(X)}F_{\Omega}([\mu])
	=\min_{\mu\in\calP_2(X),\,Q\in\Lift\Omega}\scrJ(\mu,Q).
	\]
	More precisely, a pair $(\barmu,\overline Q)$ minimizes the right-hand side if and only if $[\barmu]$ is an orbit barycenter and $\overline Q$ is optimally aligned with $\barmu$ (\cref{theorem_new_formulation_equals_the_original_orbit_barycenter}).
	In particular, fixing $\overline Q$ in a minimizing pair leaves a classical barycenter problem. Thus, for \emph{every} representative $\barmu$ of an orbit barycenter, there exists a lift $\overline Q$ for which $\barmu$ is a classical Wasserstein barycenter.
	We call a lift \emph{minimizing} if it occurs in a jointly minimizing pair. This formulation distinguishes two possible sources of non-uniqueness.
	A single minimizing lift may admit barycenters in distinct orbits, or different minimizing lifts may yield distinct barycenter orbits even when each lift has a unique barycenter.
	
	We call a lift \emph{minimizing} if it occurs in a jointly minimizing pair. This formulation distinguishes two possible sources of non-uniqueness.
	A single minimizing lift may admit barycenters in distinct orbits, or different minimizing lifts may yield distinct barycenter orbits even when each lift has a unique barycenter.
	The latter possibility is illustrated in \cref{example_non_uniqueness_flat_torus}.
	On the flat torus $\bbT_L^2$, we construct a probability law $\Omega$ assigning equal mass to two orbits of measures with smooth bounded densities.
	Although every lift of $\Omega$ admits a unique classical Wasserstein barycenter, $\Omega$ itself admits exactly two quotient Wasserstein barycenters, corresponding to two distinct optimal alignments.
	
	We note that this lift framework indeed is an analogous lifting principle for Fréchet means on quotients of finite-dimensional Riemannian manifolds, as appears in \cite{Van2025}. 
	Here we treat general laws on the Wasserstein shape space, prove existence and consistency, allow non-deterministic lifts, and derive absolute continuity and density bounds.
	
	Finally, we apply the lift framework to extend the main results regarding the absolute continuity of the Wasserstein barycenter in this quotient setting.
	Let $(M,g)$ be a complete connected Riemannian manifold with Ricci curvature bounded below.
	Since isometries preserve Riemannian volume, absolute continuity is independent of the representative of an orbit.
	Consequently, every lift $Q$ of $\Omega$ satisfies
	\[
	Q(\calP_{2,ac}(M))=\Omega\bigl(q(\calP_{2,ac}(M))\bigr).
	\]
	For any representative $\barmu$ of an orbit barycenter, choose a minimizing lift for which $\barmu$ is a classical Wasserstein barycenter. If the common value above is positive, Ma's theorem \cite{Ma2026} applied to this lift yields $\barmu\ll\Vol$ (\cref{theorem_absolutely_continuity_of_the_orbit_barycenter}).
	
	Suppose now that $M$ is compact and $n$-dimensional, and let $\calA_L$ be the set of probability measures with densities bounded by $L$ with respect to $\Vol$.
	Isometries preserve this bound, so $Q(\calA_L)=\Omega(q(\calA_L))$ for every lift $Q$.
	If $\Omega(q(\calA_L))>0$ for some $L>0$, the estimate of Kim and Pass \cite{Kim2017} gives
	\[
	\left\|\frac{d\barmu}{d\Vol}\right\|_{L^\infty(M)}
	\leq \frac{L}{C(M)\,\Omega(q(\calA_L))^n}
	\]
	for every representative $\barmu$ of an orbit barycenter, with the same geometric constant $C(M)$ as in the classical estimate (\cref{theorem_bounded_density_of_orbit_barycenter}).\\
	
	\paragraph{\textbf{Organization of the paper.}}
	\Cref{section_preliminaries} recalls the necessary background on Wasserstein spaces, barycenters, and shape spaces.
	\Cref{section_existence_and_consistency_of_quotient_barycenter} establishes existence and consistency of quotient Wasserstein barycenter.
	\Cref{section_a_counterexample_to_uniqueness} presents a counterexample to uniqueness on the flat torus: even for two orbits of measures with smooth bounded densities, the uniqueness may fail.
	\Cref{section_a_joint_optimization_formulation} develops the joint optimization formulation and identifies two possible sources of non-uniqueness associated with the counterexample proposed in the previous section.
	\Cref{section_absolute_continuity_and_density_bounds} treats absolute continuity and density bounds on Riemannian manifolds.
	
	\paragraph{\textbf{Notation and conventions.}}
	We write $(X,\sfd,\frakm)$ for a metric measure space and $\scrB$ for the Borel $\sigma$-algebra of $X$.
	We denote by $\calP(X)$ the space of Radon probability measures on $X$ and by $\calP_p(X)$ the subset of measures with finite $p$-moment, $p\in[1,+\infty)$.
	We write $W_p$ for the $L^p$-Wasserstein distance, $\Pi(\mu,\nu)$ for the set of couplings of $\mu$ and $\nu$, and $\delta_x$ for the Dirac measure at $x$.
	We use $\bbR$ for the real numbers, $\bbN$ for the nonnegative integers, and $\bbN_+:=\bbN\setminus\{0\}$.

	\section{Preliminaries}\label{section_preliminaries}
	
	In this section, we will introduce some basic concepts and theories regarding Wasserstein spaces and barycenters. 
	We will first introduce the overall framework of the Wasserstein barycenter problem, a brief review of the $L^p$-Wasserstein shape space,
	and some minimum necessary notions from metric geometry.
	We will follow the usual convention in optimal transport theory; see, e.g., \cite{AmbrosioGigli2013,Ambrosio2024,Figalli2023,Santambrogio2015} for an introduction, \cite{Villani2003,Villani2009} for a comprehensive study.
	
	In the present paper, we assume that all metric spaces $(X,\sfd)$ are proper metric spaces, i.e., every bounded closed subset is compact (note that a proper metric space is automatically Polish).
	The subgroup $\calG\leq\Isom(X,\sfd)$ in the paper is supposed to be a closed subgroup equipped with the compact-open topology.

	\subsection{Wasserstein spaces and barycenters}\label{subsection_Wasserstein_spaces_and_barycenters}
	We will first give a brief overview of the theory of Wasserstein barycenters.
	In the present paper, we only consider a general formulation of Wasserstein barycenter problems, cf. \eqref{equation_formulation_of_Wasserstein_barycenter_problem} and \eqref{equation_formulation_of_orbit_barycenter_problem}.
	Therefore, we omit the preliminary results on the finite case.
	
	Before we introduce the Wasserstein barycenters, a necessary notion is the \textit{$L^p$-Wasserstein space} over a metric space.
	As we mentioned above, we denote the set of probability measures on $(X,\sfd)$ by $\calP(X)$.
	For a $p\in[1,+\infty)$, we define the set of probability measures with finite $p$-moment by
	\begin{equation*}
		\calP_p(X):=\left\{ \mu\in\calP(X)\ \middle|\ \int_{X}\sfd(x_0,x)^pd\mu(x)<+\infty\ \operatorname{for\ some}\ x_0\in X \right\}.
	\end{equation*}
	The \textit{$L^p$-Wasserstein distance} defined on $\calP_p(X)$ is given by
	\begin{equation*}
		W_p(\mu,\nu):=\inf_{\pi\in\Pi(\mu,\nu)}\left(\int_{X\times X}\sfd(x,y)^p\,d\pi(x,y)\right)^{1/p},
	\end{equation*}
	where $\pi\in\Pi(\mu,\nu)\subset\calP(X\times X)$ means $(\Proj_1)_{\#}\pi=\mu$, $(\Proj_2)_{\#}\pi=\nu$. We call the pair $(\calP_p(X),W_p)$ the $L^p$-Wasserstein space on $X$.
	
	The general formulation of the Wasserstein barycenter problem is to find a probability measure $\mu\in\calP_2(X)$ minimizing the following functional:
	\begin{equation}\label{equation_formulation_of_Wasserstein_barycenter_problem}
		\mu\mapsto \int_{\calP_2(X)}W_2(\mu,\nu)^2d\Omega(\nu),
	\end{equation}
	where $\Omega\in\calP_2(\calP_2(X))$ is a probability measure on the space of probability measures $\calP_2(X)$ and $W_2$ is the $L^2$-Wasserstein distance on $\calP_2(X)$.
	
	The general theory of the existence of Wasserstein barycenters was first established in \cite{LeGouic2017}.
	\begin{theorem}[{\cite[Theorem 2]{LeGouic2017}},{\cite[Theorem 2.9]{Ma2026}}]
		If $(X,\sfd)$ is a proper space, then any $\Omega\in\calP_2(\calP_2(X))$ admits at least one barycenter, i.e., a minimizer $\barmu$ of \eqref{equation_formulation_of_Wasserstein_barycenter_problem}. 
	\end{theorem}
	
	For a given $\Omega\in\calP_2(\calP_2(X))$ (resp. in $\calP_2(\calS_2(X))$), we denote by $\BarCtr\Omega\subset\calP_2(X)$ (resp. $\calS_2(X)$) the set of barycenter of $\Omega$.
	One important strategy to prove the absolute continuity of the barycenter is approximation, which requires the consistency (or continuity, depending on the convention) of the barycenter.
	\begin{theorem}[{\cite[Theorem 2.2]{Ma2026}}]\label{theorem_Ma_law_of_large_numbers_for_Wasserstein_barycenter}
		Let $(X,\sfd)$ be a proper metric space. Fix an $\Omega\in\calP_2(\calP_2(X))$, and select a convergent sequence $\{\Omega_n\}\subset\calP_2(\calP_2(X))$ such that $\Omega_n\rightarrow\Omega$ with respect to $\calW_2$ in $\calP_2(\calP_2(X))$, i.e., $\calW_2(\Omega_n,\Omega)\rightarrow0$ when $n\rightarrow+\infty$.
		Denoting by $\{\barmu_n\}$ the barycenter of $\Omega_n$ for each $n\in\bbN_+$, up to subsequence, there is $W_2(\barmu_n,\barmu)\rightarrow0$ in $\calP_2(X)$ as $n\rightarrow+\infty$ where $\barmu$ is the barycenter of $\Omega$.
	\end{theorem}
	This property is sometimes called the \textit{law of large numbers for Wasserstein barycenters}, which has a clear statistical interpretation given in \cite[Section 4]{LeGouic2017}.
	We will build the same consistency result in \cref{section_existence_and_consistency_of_quotient_barycenter}.
	
	One technical lemma regarding the weak topology and $W_p$-topology in $\calP_p(X)$, where $(X,\sfd)$ is a proper metric space, is given as follows.
	\begin{lemma}[{\cite[Lemma 14]{LeGouic2017}}]\label{lemma_LeGouic_weak_topology_and_Wp_metric_topology}
		Let $(X,\sfd)$ be a proper metric space, $p\in[1,+\infty)$.
		Assume that $\{\mu_n\}\subset\calP_p(X)$ and $\mu\in\calP_p(X)$ such that $\mu_n\rightharpoonup\mu$. 
		If there exists a $\nu\in\calP_p(X)$ such that $W_p(\mu_n,\nu)\rightarrow W_p(\mu,\nu)$. 
		Then $W_p(\mu_n,\mu)\rightarrow0$ ad $n\rightarrow+\infty$.
	\end{lemma}
	
	To introduce the main results in \cite{Kim2017}, let us give some new notations as follows.
	Only in this small part, we consider a \textit{compact Riemannian manifold} $(M,g)$ instead of a proper metric space $(X,\sfd)$.
	For some $L>0$, let $\calA_L\subset\calP_{ac}(M)$ be the set of absolutely continuous probability measures whose density has $L^{\infty}$-norm less than or equal to $L$, cf. \eqref{equation_the_set_of_L_bounded_probability_densities}. 
	We denote the set of absolutely continuous probability measures with respect to the Riemannian volume measure $\Vol$ over $M$ by $\calP_{ac}(M)$.
	As a usual convention, we define $\calP_{p,ac}(M):=\calP_p(M)\cap\calP_{ac}(M)$ for any $p\in[1,+\infty)$.
	
	The main results in \cite{Kim2017} regarding the existence, uniqueness, and absolute continuity of Wasserstein barycenters are summarized as follows.
	\begin{theorem}[{\cite[Theorem 3.1]{Kim2017}}]\label{theorem_existence_theorem_in_Kim_Pass_Wasserstein_barycenter}
		Let $(M,g)$ be a compact Riemannian manifold. Assume that $\Omega\in\calP(\calP(M))$ satisfies $\Omega(\calP_{ac}(M))>0$, then there exists a unique Wasserstein barycenter $\barmu\in\calP(M)$ of $\Omega$.
	\end{theorem}
	The absolute continuity of this barycenter $\barmu$ needs more assumptions.
	\begin{theorem}[{\cite[Theorem 6.2]{Kim2017}}]\label{theorem_absolute_continuity_Kim_Pass_Wasserstein_barycenter}
		Let $(M,g)$ be a compact Riemannian manifold. Assume that $\Omega(\calA_L)>0$, then the unique barycenter $\barmu$ is absolutely continuous, and its density satisfies the following estimate
		$$
		||\bar{p}||_{\infty}\leq\frac{L}{C\Omega(\calA_L)^n}
		$$
		where $C:=C(M)$ is a constant only determined by $M$.
	\end{theorem}

	\subsection{Shape space in terms of Wasserstein geometry}\label{subsection_shape_space_in_terms_of_Wasserstein_geometry}
	
	In this subsection, we will introduce the $L^p$-Wasserstein shape space $(\calS_p(X),\calD_2)$ over a proper metric space $(X,\sfd)$ induced by a closed subgroup $\calG\leq\Isom(X,\sfd)$ properly acting on $X$.
	We only give some necessary background here; for detailed results, see \cite{Lessel2018,Lessel2025} for basic topological properties. 
	For the textbooks of isometry group, see, e.g., \cite{Alexandrino2015,Kobayashi1995}.
	
	We first note that for any $g\in\calG$ and $\mu\in\calP_p(X)$ with $p\in[1,+\infty)$, the map $g_{\#}:\mu\mapsto g_{\#}\mu\in\calP_p(X)$ indeed induces an isometric action over $\calP_p(X)$, which is denoted by $\calG_{\#}$, i.e., $\calG_{\#}\leq\Isom(\calP_p(X),W_p)$. 
	Then for any $\mu\in\calP_p(X)$, we define the orbit of $\mu$ with respect to $\calG$ by
	$$
	[\mu]=\calG_{\#}\mu:=\{ g_{\#}\mu\in\calP_p(X)\ |\ g\in\calG \}.
	$$
	Therefore, we define the shape space by
	$$
	\calS_p(X):=\calP_p(X)/\calG_{\#}.
	$$
	Throughout the paper, we use $q$ to represent the quotient map from $\calP_p(X)$ to $\calS_p(X)$.
	\begin{definition}\label{definition_shape_distance}
		We define the $L^p$-Wasserstein shape distance $\calD_p$ over $\calS_p(X)\times\calS_p(X)$ by
		$$
		\calD_p([\mu],[\nu])=\inf_{g\in\calG}W_p(\mu,g_{\#}\nu).
		$$
	\end{definition}
	
	We first recall that on a metric space $(X,\sfd)$, the $W_p$-metric topology on $\calP_p(X)$ is equivalent to the weak topology with the convergence of $p$-moment in $\calP_p(X)$, see, e.g., \cite[Lecture 8]{Ambrosio2024} or \cite[Chapter 3.1]{Figalli2023}.
	
	The following lemma states an important algebraic property of the quotient Wasserstein distance (i.e., shape distance), which was originally studied in \cite{Lessel2018}.
	\begin{lemma}[{\cite[Chapter 6.2]{Lessel2018}}]\label{lemma_important_algebraic_property_of_the_quotient_distance}
		For a closed subgroup $\calG\leq\Isom(X,\sfd)$, we have that
		$$
		\calD_p([\mu],[\nu])=\inf_{f,h\in\calG}W_p(g_{\#}\mu,h_{\#}\nu)=\inf_{g\in\calG}W_p(g_{\#}\mu,\nu)=\inf_{g\in\calG}W_p(\mu,g^{-1}_{\#}\nu)
		$$
		is a distance on $\calS_p(X)$.
		Furthermore, the minimizer always exists. That is, for any $\mu\in[\mu]$, there exists a $\nu_{\mu}\in[\nu]$ such that $\calD_p([\mu],[\nu])=W_p(\mu,\nu_{\mu})$; and $W_p(\mu,g_{\#}\nu)$ is continuous on $\calG$ for any $\mu,\nu\in\calP_p(X)$.
	\end{lemma}
	For any fixed $\mu\in[\mu]$, we call the minimizer $\nu_{\mu}\in[\nu]$ attaining the quotient distance the \textit{optimally aligned representative in $[\nu]$ with respect to $\mu$}.
	Throughout the paper, for any given $\mu,\nu\in\calP_p(X)$ with $p\in[1,+\infty)$, we define the \textit{set of optimally aligned representatives in $[\nu]$ with respect to the given $\mu$} $\Gamma_{\mu}([\nu])$ by
	\begin{equation}\label{equation_definition_of_optimally_aliged_representatives}
		\Gamma_{\mu}([\nu]):=\{ \eta\in\calP_p(X)\ |\ q(\eta)=[\nu],\ W_p(\mu,\eta)=\calD_p([\mu],[\nu])  \}.
	\end{equation}
	Thus we define the \textit{set of optimal alignment} $\OptAlg$ by
	\begin{equation}\label{equation_definition_of_optimal_alignment}
		\OptAlg(\mu,\nu):=\{ g\in\calG\ |\ W_p(\mu,g_{\#}\nu)=\calD_p([\mu],[\nu]) \}.
	\end{equation}
	This is equivalent to saying $g\in\OptAlg(\mu,\nu)$ if $g_{\#}\nu\in\Gamma_{\mu}([\nu])$ and in general, $\OptAlg(\mu,\nu)\neq\OptAlg(\nu,\mu)$ and $\Gamma_{\mu}([\nu])\neq\Gamma_{\nu}([\mu])$.
	The preceding lemma implies that under the setting of the paper, $\OptAlg(\mu,\nu)$ and $\Gamma_{\mu}([\nu])$ are always non-empty.
	This is a crucial observation for the arguments in \cref{section_existence_and_consistency_of_quotient_barycenter,section_a_joint_optimization_formulation}.

	The fundamental geometric and topological properties of $(\calS_p(X),\calD_2)$ are given below.
	\begin{theorem}[{\cite[Chapter 6.4-5]{Lessel2018}}]\label{theorem_geodesic_Polish_shape_space}
		Let $(X,\sfd)$ be a (geodesic) proper metric space, $\calG\leq\Isom(X,\sfd)$ a closed subgroup proper acting on $X$. Then we have that
		\begin{enumerate}
			\item $(\calS_p(X),\calD_p)$ is a (geodesic) Polish space;
			\item the quotient topology on $\calS_p(X)$ induced by the $W_p$-metric topology on $\calP_p(X)$ coincides with the $\calD_p$-metric topology on $\calS_p(X)$.
		\end{enumerate}
	\end{theorem}
	The Polish property of the shape space $(\calS_p(X),\calD_p)$ plays an important role in the arguments of the joint optimization formulation in \cref{section_a_joint_optimization_formulation}.

	\section{Existence and Consistency of Quotient Barycenter}\label{section_existence_and_consistency_of_quotient_barycenter}
	
	In this section, we study the existence and consistency of Wasserstein orbit barycenters. 
	More precisely, for a given \(\Omega\in\calP_2(\calS_2(X))\), we consider the problem of finding an orbit \([\mu]\in\calS_2(X)\) minimizing the \textit{Fr\'echet mean functional}
	\begin{equation}\label{equation_formulation_of_orbit_barycenter_problem}
		F_{\Omega}([\mu]):=\int_{\calS_2(X)}\calD_2([\mu],[\nu])^2\,d\Omega([\nu]).
	\end{equation}
	
	We first prove some critical lemmas for the latter use.
	The first one we need is that under our assumptions, the $\calG$-orbit of an arbitrary measure $\mu\in\calP_2(X)$ is a closed set with respect to the $W_2$-metric topology.
	\begin{lemma}\label{lemma_closed_measure_orbits}
		Let $(X,\sfd)$ be a proper metric space, $\calG\leq\Isom(X,\sfd)$ a closed subgroup. Then every $\calG$-orbit $[\mu]\subset\calP_2(X)$ of $\mu$ is closed with respect to $W_2$-metric topology.
	\end{lemma}
	\begin{proof}
		For any convergent sequence $\{g_n\}\subset\calG$, the closedness of $\calG$ implies that the limit element, denoted by $g$ belongs to $\calG$.
		Hence $(g_n)_{\#}\mu$, $g_{\#}\mu\in[\mu]$ for any $\mu\in\calP_2(X)$.
		
		It suffices to prove $W_2((g_n)_{\#}\mu,g_{\#}\mu)\to0$ as $n\to\infty$.
		We first show that for any $g\in\calG$ and $\mu\in\calP_2(X)$, $g_{\#}\mu\in\calP_2(X)$.
		This is straightforward since $\calG$ is an isometry subgroup so for any fixed $x_0\in X$ and arbitrary $x\in X$ there is
		$$
		\int_{X}\sfd(x_0,x)^2dg_{\#}\mu(x)=\int_X\sfd(g^{-1}x_0,x)^2d\mu(x) <+\infty.
		$$
		This implies $g_{\#}\mu\in\calP_2(X)$.
		
		Next, we prove the continuity of the map $g\mapsto g_{\#}\mu$.
		We prove the continuity by using the following inequality:
		\begin{equation}\label{equation_fundamental_inqeuality_of_Wasserstein_distance}
			W_2((g_n)_{\#}\mu,g_{\#}\mu)^2 \leq \int_{X} \sfd(g_nx,gx)^2d\mu(x).
		\end{equation}
		The convergence $g_n\to g$ in the compact-open topology implies pointwise convergence, i.e., $\sfd(g_nx,gx)\to0$ as $n\to\infty$ for any $x\in X$.
		Therefore, for any given base point $x_0\in X$, we have
		$$
		C_0:=\sup_{n\in\bbN_+}\sfd(gx_0,g_nx_0)^2<+\infty.
		$$
		Hence, the triangle inequality implies that for any fixed $x_0\in X$ and arbitrary $x\in X$ we have
		$$
		\sfd(g_nx,gx)^2 \leq (C_0+2\sfd(x,o))^2<+\infty. 
		$$
		Therefore we could apply the \textit{Lebesgue dominated convergence theorem}, see, e.g., \cite[Theorem 4.35]{Bercovici2016}, for the probability measure $\mu$ we have that
		$$
		\lim_{n\rightarrow\infty}W_2((g_n)_{\#}\mu,g_{\#}\mu)^2 \leq \lim_{n\rightarrow\infty}\int_{X} \sfd(g_nx,gx)^2d\mu(x)=\int_{X} \lim_{n\rightarrow\infty}\sfd(g_nx,gx)^2d\mu(x),
		$$
		which proves the continuity of the map $g\mapsto g_{\#}\mu\in\calP_2(X)$.
		
		To prove the closedness, we use some notations and arguments in the proof of \cref{lemma_compact_optimal_alignment}.
		We define $r_o(\mu)$ and $K_R$ for some $R>0$ and $\mu\in\calP_2(X)$ by
		$$
		r_o(\mu):=W_2(\delta_o,\mu)=\left(\int_{X}\sfd(o,x)^2d\mu(x)\right)^{1/2},\ K_R:=\{ g\in\calG\ |\ \sfd(o,go)\leq R \}\subset\calG.
		$$
		Then we need to show that for any $\{g_n\}\subset\calG$ such that $(g_n)_{\#}\mu\to\eta\in\calP_2(X)$ in $W_2$-metric topology, there exists a $g\in\calG$ satisfying $g_{\#}\mu=\eta\in[\mu]$.
		Therefore, for the sequence $\{g_n\}\subset\calG$, we have
		\begin{align*}
			\sfd(o,g_no) & \leq W_2(\delta_o,\eta)+W_2(\eta,(g_n)_{\#}\mu)+W_2(\delta_{g_no},(g_n)_{\#}\mu)\\
			& = r_o(\eta)+W_2(\eta,(g_n)_{\#}\mu)+r_o(\mu).
		\end{align*}
		Since $\{(g_n)_{\#}\mu\}$ is a convergent sequence, the supremum of the R.H.S. of the inequality above is finite.
		That is, there exists a sufficiently large $R>0$ such that $\sfd(x,g_no)<R$.\\
		According to \cite[Theorem 2.2]{Kramer2022}, $K_R$ is compact in $\calG$ for any $R>0$, and the above inequality shows that $\{g_n\}\subset K_R$ for this large $R>0$.
		So, for notational convenience, we assume the whole sequence is convergent and denote the limit by $g\in K_R$.
		Finally, by the continuity of the map $g\mapsto g_{\#}\mu$ and the uniqueness of the limit in $W_2$-metric topology, we can conclude that
		$$
		W_2((g_n)_{\#}\mu,\eta)=W_2((g_n)_{\#}\mu,g_{\#}\mu)\rightarrow0\ \implies\ \eta=g_{\#}\mu\in[\mu].
		$$
		This concludes the proof.
	\end{proof}

	The following lemma is one of the foundations of the techniques used in the paper.
	\begin{lemma}\label{lemma_compact_optimal_alignment}
		Let $(X,\sfd)$ be a proper metric space, $\calG\leq\Isom(X,\sfd)$ a closed subgroup properly acting on $X$. 
		Then for any $\mu\in\calP_2(X)$, its $\calG$-orbit $[\mu]\subset\calP_2(X)$ is closed with respect to $W_2$. Furthermore, for any $\nu\in\calP_2(X)$, $\OptAlg(\mu,\nu)$ is compact in $\calG$.
	\end{lemma}
	
	\begin{proof}
		We fix an arbitrary point $o\in X$ (for notational simplicity, we use $o$ instead of $x_0$).
		Define $r_o(\mu):=W_2(\delta_o,\mu)$ for any $\mu\in\calP_2(X)$. Then, the triangle inequality and elementary properties of the $L^2$-Wasserstein distance imply that
		\begin{equation}\label{equation_fundamental_triangle_inequality}
			\sfd(o,go)=W_2(\delta_o,\delta_{go})\leq r_o(\mu)+W_2(\mu,g_{\#}\nu)+r_o(\nu).
		\end{equation}
		Then we consider the set $K_R$ defined by
		$$
		K_R:=\{ g\in\calG\ |\ \sfd(o,go)\leq R \}\subset\calG
		$$
		for any $R>0$.
		According to \cite[Theorem 2.2]{Kramer2022}, the set $K_R$ is compact in $\calG$ for any $R>0$.
		
		Next, for any $g\in G$, by the property of Wasserstein distance and the triangle inequality, we have
		\begin{equation}\label{equaiton_technical_inequality_for_compactness_of_OptAlg}
			\sfd(o,go)=W_2(\delta_o,\delta_{go})\leq W_2(\delta_o,\mu)+W_2(\mu,g_{\#}\nu)+W_2(\nu,\delta_o)=r_o(\mu)+W_2(\mu,g_{\#}\nu)+r_o(\nu).
		\end{equation}
		This implies that for any $C>0$, the following inclusion naturally holds:
		\begin{equation}\label{equation_inclusion_of_bounded_isometries}
			\{ g\in\calG\ |\ W_2(\mu,g_{\#}\nu)\leq C \}\subset K_{r_o(\mu)+C+r_o(\nu)}\subset\calG.
		\end{equation}
		The former is the sublevel set of the continuous function $g\mapsto W_2(\mu,g_{\#}\nu)$ for any $\mu,\nu\in\calP_2(X)$ (the continuity follows from \cref{lemma_important_algebraic_property_of_the_quotient_distance,lemma_closed_measure_orbits}).
		Therefore, it is closed in a compact set; hence let $C:=\calD_2([\mu],[\nu])$, we have that
		$$
		\OptAlg(\mu,\nu)=\{g\in\calG\ |\ W_2(\mu,g_{\#}\nu)\leq\calD_2([\mu],[\nu])\}\subset\calG
		$$
		is compact.
	\end{proof}
	
	We are ready to prove the existence of the quotient Wasserstein barycenter.
	
	\begin{theorem}\label{theorem_existence_of_orbit_barycenter}
		Let $(X,\sfd)$ be a proper metric space, $\calG\leq\Isom(X,\sfd)$ a closed subgroup acting properly on $X$. 
		Then for any $\Omega\in\calP_2(\calS_2(X))$, we have that $\BarCtr\Omega$ is non-empty.
	\end{theorem}
	\begin{proof}
		To prove that there exists a $[\barmu]\in\calS_2(X)$ such that $F_{\Omega}([\barmu])=\inf_{[\mu]\in\calS_2(X)}F_{\Omega}([\mu])$, we first select a reference base point $[\delta_o]=q(\delta_o)$ for some $o\in X$.
		$\Omega\in\calP_2(\calS_2(X))$ implies that
		$$
		F_{\Omega}([\delta_o])=\int_{\calS_2(X)}\calD_2([\delta_o],[\nu])^2d\Omega([\nu])<+\infty.
		$$
		The triangle inequality and the convexity of $t\mapsto t^2$ further implies that for an arbitrary $[\mu]\in\calS_2(X)$, there is
		$$
		F_{\Omega}([\mu])\leq 2\calD_2([\delta_o],[\mu])^2+2F_{\Omega}([\delta_o])<+\infty.
		$$
		Therefore, the barycenter energy $E(\Omega)$ is finite on $\calS_2(X)$. Denote $F_{\Omega}([\delta_o])$ by $m$, we have
		$$
		0\leq l:=\inf_{[\mu]\in\calS_2(X)}F_{\Omega}([\mu])\leq F_{\Omega}([\delta_o]):=m<+\infty.
		$$
		Next, we select a minimizing sequence $\{[\mu_n]\}\subset\calS_2(X)$ such that $F_{\Omega}([\mu_n])\rightarrow l$ as $n\rightarrow+\infty$ and $F_{\Omega}([\mu_n])\leq l+\frac{1}{n}$.
		Hence, the triangle and Minkowski inequalities imply 
		\begin{equation}\label{equation_upper_bound_of_minimizing_sequece}
			\calD_2([\mu_n],[\delta_o])\leq \left( \int_{\calS_2(X)}\calD_2([\mu_n],[\nu])^2d\Omega([\nu]) \right)^{1/2}+\left( \int_{\calS_2(X)}\calD_2([\delta_o],[\nu])^2d\Omega([\nu]) \right)^{1/2},
		\end{equation}
		which implies that $\calD_2([\mu_n],[\delta_o])\leq\sqrt{m+1}+\sqrt{m}=:C$. 
		
		Next, for the base point reference measure $\delta_o\in\calP_2(X)$, we construct a sequence $\{\mu_n\}\subset\calP_2(X)$ as follows.
		We select $\mu_n\in\Gamma_{\delta_o}([\mu_n])$ for each $n\in\bbN_+$.
		Therefore, we have
		\begin{equation}\label{equation_upper_bound_of_2_moment}
			\int_X\sfd_g(o,x)^2d\mu_n(x)=W_2(\delta_o,\mu_n)^2=\calD_2([\delta_o],[\mu_n])^2\leq C^2\ \implies\ \sup_{n\in\bbN_+}\int_{X}\sfd_g(o,x)^2d\mu_n<+\infty.
		\end{equation}
		Consider the mass of $\mu_n$ on $X\setminus\overline{B}_X(o,R)$ for any $R>0$, there is
		\begin{align*}
			\mu_n(X\setminus\overline{B}_X(o,R)) & = \mu_n\left( \{x\in X\ |\ \sfd_g(x,o)>R\} \right)=\int_{\{x\in X\ |\ \sfd_g(x,o)>R\}}1d\mu_n(x)\\
			& \leq \int_{\{x\in X\ |\ \sfd_g(x,o)>R\}}\frac{\sfd_g(x,o)^2}{R^2}d\mu_n(x)\\
			& \leq \int_{\{x\in X\ |\ \sfd_g(x,o)>R\}}\frac{\sfd_g(x,o)^2}{R^2}d\mu_n(x)+\int_{\{x\in X\ |\ \sfd_g(x,o)\leq R\}}\frac{\sfd_g(x,o)^2}{R^2}d\mu_n(x)\\
			& \leq \frac{C^2}{R^2}.
		\end{align*}
		For an arbitrarily small $\varepsilon>0$, we select a sufficiently large $R>0$ implies that there exists a compact set $\overline{B}_X(o,R)\subset X$ (since $(X,\sfd)$ is proper), such that for any $n\in\bbN_+$, there is $\mu_n(X\setminus\overline{B}_X(o,R))<\varepsilon$. 
		Hence the sequence $\{\mu_n\}$ is \textit{tight}, and the \textit{Prokhorov theorem}, see, e.g., \cite[Theorem 8.6.2, Vol.II]{Bogachev2007}, implies that there exists a weakly convergent subsequence of $\{\mu_n\}$.
		For notational simplicity, we assume the whole sequence is weakly convergent.
		
		We denote the limit measure by $\barmu\in\calP(X)$. Currently, we do not know if this $\barmu$ admits a finite $2$-moment.
		Fortunately, the continuity of the map $x\mapsto\sfd_g(o,x)^2$ and \cite[Lemma 8.13]{Ambrosio2024} imply that
		$$
		\int_X\sfd_g(o,x)^2d\barmu(x)\leq\liminf_{n\rightarrow+\infty}\int_X\sfd_g(o,x)^2d\mu_n(x)\leq C^2<+\infty.
		$$
		Hence we conclude that $\barmu\in\calP_2(X)$, and the candidate of the orbit barycenter $[\barmu]=q(\barmu)$ exactly belongs to $\calS_2(X)$.
		To show that $[\barmu]$ really is an orbit barycenter, we need to show that for any fixed $[\nu]\in\calS_2(X)$, there is
		\begin{equation}\label{equation_weak_lower_semicontinuity_of_shape_distance_non_compact}
			\calD_2([\barmu],[\nu])^2\leq \liminf_{n\rightarrow+\infty}\calD_2([\mu_n],[\nu])^2=:\ell^2.
		\end{equation}
		If $\ell=+\infty$, the statement trivially holds, so we assume $\ell<+\infty$. For notational simplicity, we assume the whole sequence is the minimizing sequence approaching this infimum $\ell^2$.
		For each $n\in\bbN_+$, we select $h_n\in\OptAlg(\mu_n,\nu)$, i.e., $(h_n)_{\#}\nu\in\Gamma_{\mu_n}([\nu])$.
		Note that \eqref{equation_fundamental_triangle_inequality} implies that
		\begin{equation}\label{equation_lower_semicontinuity_of_quotient_distance}
			\begin{split}
				\sfd_g(o,h_n(o)) &\leq W_2(\delta_o,\mu_n)+W_2(\mu_n,(h_n)_{\#}\nu)+W_2(\delta_o,\nu)\\
				& \leq C+\calD_2([\mu_n],[\nu])+W_2(\delta_o,\nu)
			\end{split}.
		\end{equation}
		Repeating the arguments of the compactness of $K_R$ in \cref{lemma_compact_optimal_alignment}, we can conclude that there exists a $h\in\calG$ such that, up to subsequence, $h_n\rightarrow h$ in $\calG$ as $n\rightarrow+\infty$ and $(h_n)_{\#}\nu\rightarrow h_{\#}\nu$ with respect to $W_2$, hence $(h_n)_{\#}\nu\rightharpoonup h_{\#}\nu$ in $\calP_2(M)$.
		Applying the lower semi-continuity of $W_2^2$ with respect to $(\mu_n,(h_n)_{\#}\nu)$, see, e.g., \cite[Proposition 3.5]{AmbrosioGigli2013}, we have that
		$$
		\calD_2([\barmu],[\nu])^2\leq W_2(\barmu,h_{\#}\nu)^2\leq\liminf_{n\rightarrow+\infty}W_2(\mu_n,(h_n)_{\#}\nu)^2=\liminf_{n\rightarrow+\infty}\calD_2([\mu_n],[\nu])^2=\ell^2.
		$$
		This shows the desired inequality \eqref{equation_weak_lower_semicontinuity_of_shape_distance_non_compact}.
		
		Finally, combining with the \textit{Fatou's lemma}, see, e.g., \cite[Theorem 2.8.3, Vol.I]{Bogachev2007}, we have that
		\begin{align*}
			F_{\Omega}([\barmu]) & = \int_{\calS_2(X)}\calD_2([\barmu],[\nu])^2d\Omega([\nu])\leq\int_{\calS_2(X)}\liminf_{n\rightarrow+\infty}\calD_2([\mu_n],[\nu])^2d\Omega([\nu])\\
			& \leq \liminf_{n\rightarrow+\infty}\int_{\calS_2(X)}\calD_2([\mu_n],[\nu])^2d\Omega([\nu])\\
			& = \liminf_{n\rightarrow+\infty}F_{\Omega}([\mu_n])=l.
		\end{align*}
		Thus, we have shown that $[\barmu]\in\calS_2(X)$ attains the infimum of the Fr\'echet mean functional over $\calS_2(X)$, i.e., is the orbit barycenter of $\Omega\in\calP_2(\calS_2(X))$.
	\end{proof}
	
	The consistency theory, or the \textit{law of large numbers for the Wasserstein orbit barycenter}, cf. \cref{theorem_Ma_law_of_large_numbers_for_Wasserstein_barycenter}, can be established as well.
	
	\begin{theorem}\label{theorem_consistency_of_orbit_barycenter}
		Let $(X,\sfd)$ be a proper metric space, $\calG\leq\Isom(X,\sfd)$ a closed subgroup acting properly on $X$. 
		Assume that $\{\Omega_n\}\subset\calP_2(\calS_2(X))$ and $\calW_2(\Omega_n,\Omega)\rightarrow0$ as $n\rightarrow+\infty$.
		Denote by $[\barmu_n]\in\BarCtr\Omega_n$ the orbit barycenter of $\Omega_n$ for any $n\in\bbN_+$.
		Then, the sequence $\{[\barmu_n]\}$ is compact in $\calD_2$-metric topology and every accumulation point is an orbit barycenter of $\Omega$ on $\calS_2(X)$.
	\end{theorem}
	\begin{proof}
		To prove the consistency of Wasserstein orbit barycenters, we first denote $F_n([\mu]):=F_{\Omega_n}([\mu])$, and $F([\mu])=F_{\Omega}([\mu])$ for any $[\mu]\in\calS_2(X)$.
		We also denote by $E_n:=E(\Omega_n)$ and $E:=E(\Omega)$ the barycenter energy of $\Omega_n$ and $\Omega$, respectively.
		
		The first step is to build the convergence result of the orbit barycenter energy, i.e., the convergence of the minimum values.
		We note that
		$$
		\sqrt{F_n([\mu])}=\left( \int_{\calS_2(X)}\calD_2([\mu],[\eta])^2d\Omega_n([\eta]) \right)^{1/2}=\| \calD_2([\mu],[\eta])\|_{L^2(\Upsilon_n)}
		$$
		where $\Upsilon_n\in\Pi(\Omega_n,\Omega)\subset\calP_2(\calS_2(X)\times\calS_2(X))$ is the optimal transport plan between $\Omega_n$ and $\Omega$. 
		Similarly, we have $\sqrt{F([\mu])}=\| \calD_2([\mu],[\nu]) \|_{L^2(\Upsilon_n)}$ so that the triangle inequality implies
		\begin{equation}\label{equation_pointwise_convergence_of_Frechet_mean_functionals}
			| \sqrt{F_n([\mu])}-\sqrt{F([\mu])} |\leq \| \calD_2([\mu],[\eta])-\calD_2([\mu],[\nu]) \|_{L^2(\Upsilon_n)}\leq \| \calD_2([\eta],[\nu]) \|_{L^2(\Upsilon_n)}.
		\end{equation}
		One should note that
		\begin{equation}\label{equation_L2_Wasserstein_distance_of_hyper_prob_meas}
			\| \calD_2([\eta],[\nu]) \|_{L^2(\Upsilon_n)}=\left( \int_{\calS_2(X)\times\calS_2(X)}\calD_2([\eta],[\nu])^2d\Upsilon_n([\eta],[\nu]) \right)^{1/2}=\calW_2(\Omega_n,\Omega).
		\end{equation}
		The assumption $\calW_2(\Omega_n,\Omega)\rightarrow0$ as $n\rightarrow+\infty$ implies that the square root of Fr\'echet mean functional $F_n$ uniformly converges for any $n\in\bbN_+$.
		Therefore, according to the existence of orbit barycenter, \cref{theorem_existence_of_orbit_barycenter}, the fact $E_n=F_n([\barmu_n])=\inf_{\calS}F_n$ and $E=\inf_{\calS}F$, one can conclude from \eqref{equation_pointwise_convergence_of_Frechet_mean_functionals} and \eqref{equation_L2_Wasserstein_distance_of_hyper_prob_meas} that
		\begin{equation}\label{equation_convergence_of_orbit_barycenter_energies_non_compact}
			|\sqrt{E_n}-\sqrt{E}|\leq \calW_2(\Omega_n,\Omega)=:\varepsilon_n\rightarrow0,\ \operatorname{as}\ n\rightarrow+\infty.
		\end{equation}
		Substituting $[\mu]$ by $[\barmu_n]$ in \eqref{equation_pointwise_convergence_of_Frechet_mean_functionals}, combining with \eqref{equation_convergence_of_orbit_barycenter_energies_non_compact}, we conclude that
		\begin{equation}\label{equation_convergent_orbit_barycenter_energy}
			|\sqrt{F([\barmu_n])}-\sqrt{E_n}|\leq\varepsilon_n,\ |\sqrt{E_n}-\sqrt{E}|\leq\varepsilon_n\ \implies\ |\sqrt{F([\barmu_n])}-\sqrt{E}|\leq\varepsilon_n.
		\end{equation}
		Hence we obtain the convergence of the orbit barycenter energy, i.e., the minimum value of the Fr\'echet mean functionals. Particularly, for $F$, $\{[\barmu_n]\}$ becomes a minimizing sequence.
		
		Next, we need to construct a sequence $\{\barmu_n\}\subset\calP_2(X)$ with $\barmu_n\in[\barmu_n]$ for each $n\in\bbN_+$ whose weak limit $\barmu\in\calP_2(X)$ (up to subsequence) belongs to a candidate barycenter orbit.
		We adopt the same proof strategy as in \cref{theorem_existence_of_orbit_barycenter}.
		Selecting an arbitrary base point $o\in X$ and the associated reference measure and its $\calG$-orbit $\delta_o$ and $[\delta_o]=q(\delta_o)$, respectively.
		The deduction of \eqref{equation_upper_bound_of_minimizing_sequece} again implies that
		$$
		\calD_2([\barmu_n],[\delta_o])\leq \sqrt{E_n}+m_n,
		$$
		where $m_n:=\sqrt{F_n([\delta_o])}$, $m_o:=\sqrt{F([\delta_o])}$. Note that \eqref{equation_L2_Wasserstein_distance_of_hyper_prob_meas} automatically implies $|m_n-m_o|\leq\varepsilon_n$ so that $\{m_n\}$ is a sequence of bounded non-negative real numbers.
		Therefore, combining with the minimizing property of $[\barmu_n]$, we can conclude that
		\begin{equation}\label{equation_bounded_shape_distance_for_consistency}
			\calD_2([\barmu_n],[\delta_o])\leq 2m_n\leq 2\sup_{n\in\bbN_+} m_n<+\infty,
		\end{equation}
		which implies that $\{[\barmu_n]\}$ is a bounded minimizing sequence.
		
		Consequently, for the base measure $\delta_o$, we select $\barmu_n$ from $\Gamma_{\delta_o}([\barmu_n])$, i.e., for any such $\barmu_n$ we have $\calD_2([\delta_o],[\barmu_n])=W_2(\delta_o,\barmu_n)$ for any $n\in\bbN_+$.
		Therefore, \eqref{equation_bounded_shape_distance_for_consistency} immediately implies that
		\begin{equation}\label{equation_bounded_optimally_aligned_distance}
			\sup_{n\in\bbN_+}\int_{X}\sfd_g(o,x)^2d\barmu_n(x)<+\infty.
		\end{equation}
		Repeating the arguments in \cref{theorem_existence_of_orbit_barycenter} yields $\barmu\in\calP(X)$ such that $\barmu_n\rightharpoonup\barmu$ (up to subsequence) and $\barmu$ has a finite $2$-moment.
		
		To conclude that $[\barmu]\in\BarCtr\Omega$ is an accumulation point of $\{[\barmu_n]\}$ in the $\calD_2$-metric topology, we need to split the proof into several steps.
		Firstly, as we have seen in \cref{theorem_existence_of_orbit_barycenter}, the uniform bound \eqref{equation_bounded_optimally_aligned_distance} implies that for any given $[\nu]\in\calS_2(X)$ we have
		\begin{equation}\label{equation_lower_semicontinuity_of_orbit_barycenter}
			\calD_2([\barmu],[\nu])^2\leq\liminf_{n\rightarrow+\infty}\calD_2([\barmu_n],[\nu])^2,
		\end{equation}
		which essentially is \eqref{equation_weak_lower_semicontinuity_of_shape_distance_non_compact}.
		Therefore, the \textit{Fatou's lemma} and the convergence of orbit barycenter energy \eqref{equation_convergence_of_orbit_barycenter_energies_non_compact} imply the following 
		\begin{equation}\label{equation_the_weak_limit_candidate_of_orbit_barycenter}
			F([\barmu])\leq\liminf_{n\rightarrow+\infty}F([\barmu_n])=E\ \implies\ F([\barmu])=E=\inf_{[\mu]\in\calS_2(X)}F_{\Omega}([\mu]),
		\end{equation}
		which is equivalent to say $[\barmu]\in\BarCtr\Omega$.
		
		The next step is to prove that $\calD_2([\barmu_n],[\barmu])\to0$ as $n\to+\infty$ (for notational simplicity, we assume the whole sequence is convergent as above).
		We note that in the previous step, we have shown that $\barmu_n\rightharpoonup\barmu$ and $\barmu\in\calP_2(X)$. This is not equivalent to saying $W_2(\barmu_n,\barmu)\rightarrow0$ since we only prove that $\barmu$ has a finite $2$-moment but not the convergence of $2$-moments.
		Hence we cannot use the $1$-Lipschitz continuity of $q$ to conclude $\calD_2([\barmu_n],[\barmu])\leq W_2(\barmu_n,\barmu)\rightarrow0$.
		So we need a new approach to show the convergence on the shape space.
		
		The key ingredient of the proof is the $\Omega$-a.e. convergence implied by the $L^1(\calS_2(X),\Omega)$-norm convergence.
		The facts 
		\begin{align*}
			&\calD_2([\barmu],[\nu])^2\leq\liminf_{n\rightarrow+\infty}\calD_2([\barmu_n],[\nu])^2,\\ &F([\barmu_n])=\int_{\calS_2(X)}\calD_2([\barmu_n],[\nu])^2d\Omega([\nu])\rightarrow\int_{\calS_2(X)}\calD_2([\barmu],[\nu])^2d\Omega([\nu])=E=F([\barmu]),
		\end{align*}
		indeed imply that 
		\begin{equation}\label{equation_L1_convergence_of_orbit_barycenter_shape_distance}
			\calD_2([\barmu_n],\cdot)\rightarrow \calD_2([\barmu],\cdot)\ \operatorname{in}\ L^1(\calS_2(X),\Omega)\ \operatorname{norm}.
		\end{equation}
		This follows from the fact that the integral of the positive and negative parts of $\calD_2([\barmu_n],\cdot)-\calD_2([\barmu],\cdot)$ with respect to $\Omega$ approaches $0$ as $n\to+\infty$ (note that $\Omega$ is a probability measure with finite $2$-moment so that the \textit{Lebesgue dominated convergence theorem}, see, e.g., \cite[Theorem 2.8.1, Vol.I]{Bogachev2007}, is applicable).
		
		Therefore, up to subsequence, one can have that $\calD_2([\barmu_n],\cdot)\rightarrow \calD_2([\barmu],\cdot)$ $\Omega$-a.e. on $\calS_2(X)$.
		Selecting a $[\nu_0]\in\Supp\Omega$ such that the convergence holds leads to 
		\begin{equation}\label{equation_Omega_ae_convergent_orbit_barycenter_distance}
			\calD_2([\barmu_n],[\nu_0])\rightarrow \calD_2([\barmu],[\nu_0]).
		\end{equation}
		Then, fix an arbitrary representative $\nu_0\in[\nu_0]$ and $h_n\in\OptAlg(\barmu_n,\nu_0)$ so that $W_2(\barmu_n,(h_n)_{\#}\nu_0)=\calD_2([\barmu_n],[\nu_0])$ for any $n\in\bbN_+$.
		Here $\mu_n\in\Gamma_{\delta_o}([\mu_n])$ as above.
		Applying \eqref{equation_fundamental_triangle_inequality} again, we obtain
		$$
		\sfd_g(o,h_n(o))\leq W_2(\delta_o,\barmu_n)+W_2(\barmu_n,(h_n)_{\#}\nu_0)+W_2(\delta_o,\nu_0).
		$$
		Therefore, repeating the arguments in \cref{lemma_compact_optimal_alignment} yields that there exists a $h\in\calG$ such that $h_n\to h$ in $\calG$ and 
		\begin{equation}\label{equation_W2_convergent_aligned_representatives}
			W_2((h_n)_{\#}\nu_0,h_{\#}\nu_0)\rightarrow0.
		\end{equation}
		Hence the triangle inequality, \eqref{equation_Omega_ae_convergent_orbit_barycenter_distance}-\eqref{equation_W2_convergent_aligned_representatives} and the fact that $h_n\in\OptAlg(\barmu_n,\nu_0)$ together imply that
		\begin{equation}\label{equation_optimally_aligned_convergence}
			W_2(\barmu_n,h_{\#}\nu_0)\rightarrow \calD_2([\barmu],[\nu_0]).
		\end{equation}
		On the other hand, the $1$-Lipschitz continuity of $q$ with respect to $W_2$ implies that $\calD_2([\barmu],[\nu_0])\leq W_2(\barmu,h_{\#}\nu_0)$ always holds.
		Conversely, the lower semi-continuity of $W_2$ in the weak topology and \eqref{equation_optimally_aligned_convergence} shows that
		$$
		W_2(\barmu,h_{\#}\nu_0)\leq \liminf_{n\rightarrow+\infty}W_2(\barmu_n,h_{\#}\nu_0)=\calD_2([\barmu],[\nu_0]).
		$$
		Consequently, we have that 
		\begin{equation}\label{equation_fixed_orbit_barycenter_representative_convergence}
			W_2(\barmu_n,h_{\#}\nu_0)\rightarrow W_2(\barmu,h_{\#}\nu_0).
		\end{equation}
		Finally, \cref{lemma_LeGouic_weak_topology_and_Wp_metric_topology} implies that $\barmu_n\rightarrow\barmu$ in $W_2$-metric topology. 
		Therefore, the $1$-Lipschitz continuity of $q$ further implies that
		$$
		\calD_2([\barmu_n],[\barmu])\leq W_2(\barmu_n,\barmu)\rightarrow0,
		$$
		which implies that $[\barmu]\in\BarCtr\Omega$ is an accumulation point with respect to $\calD_2$ in $\calS_2(X)$.
		Hence, we conclude the proof.
	\end{proof}
	
	The existence and consistency of Wasserstein orbit barycenters will play important roles in \cref{section_a_joint_optimization_formulation}.
	In the next section, we will see that even in a very regular setting, the uniqueness of quotient Wasserstein barycenters may fail.

	\section{Non-uniqueness of quotient Wasserstein barycenters}\label{section_a_counterexample_to_uniqueness}
	
	The consistency result in \cref{theorem_consistency_of_orbit_barycenter} leaves open whether the limiting law has a unique quotient barycenter.
	The following example shows how two optimal alignments can give rise to distinct barycenters even when the Wasserstein geodesic is unique for each fixed alignment.
	
	\begin{example}\label{example_non_uniqueness_flat_torus}
		Let $X=\bbT_L^2:=\bbR^2/L\bbZ^2$ be the flat torus of side length $L>0$, and let $\calG=\{\Id,\iota\}$, where $\iota$ is inversion about the origin.
		There exist $\mu_0,\mu_1\in\calP_2(X)$ with smooth bounded densities with respect to $\Vol$ such that
		\[
		\Omega:=\tfrac12\delta_{[\mu_0]}+\tfrac12\delta_{[\mu_1]}\in\calP_2(\calS_2(X))\qquad\text{and}\qquad\#\BarCtr\Omega=2.
		\]
		Moreover, every $Q\in\calP_2(\calP_2(X))$ satisfying $q_{\#}Q=\Omega$ has a unique classical Wasserstein barycenter.
	\end{example}
	
	\begin{proof}
		Let $\phi\colon\bbR^2\to X$ be the canonical projection, so that $\iota(\phi(x))=\phi(-x)$ and
		\[
		\sfd(\phi(x),\phi(y))=\min_{k\in L\bbZ^2}\lVert x-y-k\rVert.
		\]
		In particular, $X$ is compact and $\calG$ is a finite subgroup of $\Isom(X,\sfd)$, so the standing assumptions hold.
		
		\emph{Translated measures.}
		Choose $a,\varepsilon>0$ with $\sqrt{2}\,a+2\varepsilon<L/2$.
		Let $\widetilde\rho$ be a probability measure on $\bbR^2$ with a smooth even density supported in $B(0,\varepsilon)$.
		For $u\in\bbR^2$, set
		\[
		\tau_u(x):=x+u,\qquad\widetilde\rho_u:=(\tau_u)_{\#}\widetilde\rho,\qquad\rho_u:=\phi_{\#}\widetilde\rho_u.
		\]
		Since $\varepsilon<L/2$, the projection $\phi$ restricts to an injective local isometry on $B(u,\varepsilon)$.
		Thus each $\rho_u$ has a smooth bounded density on $X$, and evenness gives $\iota_{\#}\rho_u=\rho_{-u}$.
		We claim that
		\begin{equation}\label{equation_torus_translation_distance}
			W_2(\rho_u,\rho_v)=\lVert u-v\rVert\qquad\text{whenever}\qquad\lVert u-v\rVert+2\varepsilon<L/2.
		\end{equation}
		Indeed, for $x\in B(u,\varepsilon)$ and $y\in B(v,\varepsilon)$ we have $\lVert x-y\rVert<L/2$.
		Thus $\sfd(\phi(x),\phi(y))=\lVert x-y\rVert$.
		Using the inverse of $\phi$ on each ball, we can therefore lift every $\pi\in\Pi(\rho_u,\rho_v)$ to a coupling $\widetilde\pi\in\Pi(\widetilde\rho_u,\widetilde\rho_v)$ with the same cost.
		By Jensen's inequality,
		\[
		\int_{X\times X}\sfd(x,y)^2\,d\pi(x,y)=\int_{X\times X}\lVert x-y\rVert^2\,d\widetilde\pi\geq\left\lVert\int_{X\times X}(x-y)\,d\widetilde\pi\right\rVert^2=\lVert u-v\rVert^2.
		\]
		The last equality follows from the means of the two marginals.
		By strict convexity, equality in Jensen's inequality holds precisely when $x-y=u-v$ for $\widetilde\pi$-almost every $(x,y)$.
		This determines the coupling from its first marginal.
		Hence the projection of $(\tau_u,\tau_v)_{\#}\widetilde\rho$ is the unique optimal coupling, which proves \eqref{equation_torus_translation_distance}.
		
		\emph{Two optimal alignments.}
		Set $u_0=(a,0)$, $u_1=(0,a)$ and $\mu_i=\rho_{u_i}$ for $i=0,1$. 
		Since $u_0$ and $u_1$ are orthogonal, \eqref{equation_torus_translation_distance} gives
		\[
		W_2(\mu_0,\mu_1)=W_2(\mu_0,\iota_{\#}\mu_1)=\sqrt{2}\,a.
		\]
		Thus $\OptAlg(\mu_0,\mu_1)=\{\Id,\iota\}$ and $D:=\calD_2([\mu_0],[\mu_1])=\sqrt{2}\,a$.
		For each sign, consider the curve
		\[
		\nu_t^\pm:=\rho_{(1-t)u_0\pm tu_1},\qquad 0\leq t\leq1.
		\]
		Applying \eqref{equation_torus_translation_distance} to two centers on the same segment yields
		\[
		W_2(\nu_s^\pm,\nu_t^\pm)=|s-t|D,\qquad s,t\in[0,1].
		\]
		Thus $\nu_t^\pm$ is a constant-speed Wasserstein geodesic from $\mu_0$ to $\rho_{\pm u_1}$.
		It is unique. Indeed, fix $0<t<1$ and write $r=W_2(\mu_0,\eta)$ and $s=W_2(\eta,\rho_{\pm u_1})$ for $\eta\in\calP_2(X)$.
		Then
		\[
		(1-t)r^2+ts^2\geq t(1-t)(r+s)^2\geq t(1-t)D^2.
		\]
		At time $t$ on any such geodesic we have $r=tD$ and $s=(1-t)D$.
		Thus the point at time $t$ attains this lower bound and is therefore a barycenter of $(1-t)\delta_{\mu_0}+t\delta_{\rho_{\pm u_1}}$.
		Since $X$ is a compact connected Riemannian manifold and both endpoint measures are absolutely continuous, this barycenter is unique by \cref{theorem_existence_theorem_in_Kim_Pass_Wasserstein_barycenter}.
		This determines the geodesic at every $t\in(0,1)$.
		
		\emph{Two distinct quotient midpoints.}
		Set
		\[
		v_\pm:=\tfrac12(u_0\pm u_1),\qquad\barmu_\pm:=\nu_{1/2}^\pm=\rho_{v_\pm}.
		\]
		Then
		$W_2(\mu_0,\barmu_\pm)=W_2(\barmu_\pm,\rho_{\pm u_1})=D/2$.
		Since $q$ is $1$-Lipschitz and $q(\rho_{\pm u_1})=[\mu_1]$, the triangle inequality gives
		\[
		D\leq\calD_2([\mu_0],[\barmu_\pm])+\calD_2([\barmu_\pm],[\mu_1])\leq D/2+D/2=D.
		\]
		Both projected distances are therefore $D/2$.
		Moreover, since $v_+-v_-=u_1$ and $v_++v_-=u_0$, another application of \eqref{equation_torus_translation_distance} yields
		\[
		\calD_2([\barmu_+],[\barmu_-])=\min\{\lVert v_+-v_-\rVert,\lVert v_++v_-\rVert\}=a>0.
		\]
		
		\emph{Identification of all barycenters.}
		For any $[\mu]\in\calS_2(X)$, put $r_i=\calD_2([\mu],[\mu_i])$.
		Then
		\[
		F_\Omega([\mu])=\tfrac12(r_0^2+r_1^2)\geq\tfrac14(r_0+r_1)^2\geq\tfrac14D^2,
		\]
		with equality throughout if and only if $r_0=r_1=D/2$.
		Consequently,
		\[
		F_\Omega([\barmu_+])=F_\Omega([\barmu_-])=E(\Omega)=a^2/2.
		\]
		
		To exclude further minimizers, consider the two laws
		\[
		Q_\pm:=\tfrac12\delta_{\mu_0}+\tfrac12\delta_{\rho_{\pm u_1}},\qquad q_{\#}Q_\pm=\Omega.
		\]
		The preceding argument at $t=1/2$ gives $\BarCtr Q_\pm=\{\barmu_\pm\}$.
		More generally, every $Q$ with $q_{\#}Q=\Omega$ is concentrated on $[\mu_0]\cup[\mu_1]=\{\rho_{u_0},\rho_{-u_0},\rho_{u_1},\rho_{-u_1}\}$.
		Thus $Q(\calP_{2,ac}(X))=1$, and the Kim--Pass theorem again gives uniqueness of its classical barycenter.
		
		Now let $[\mu]\in\BarCtr\Omega$.
		Choose $\eta\in[\mu]$ optimally aligned with $\mu_0$, and then choose a sign so that $\rho_{\pm u_1}$ is optimally aligned with $\eta$.
		Both choices are possible since $\calG$ is finite.
		Since $[\mu]$ is a midpoint, we obtain
		\[
		W_2(\mu_0,\eta)=W_2(\eta,\rho_{\pm u_1})=D/2.
		\]
		The midpoint criterion in $(\calP_2(X),W_2)$ now yields $\eta\in\BarCtr Q_\pm$, so $\eta=\barmu_\pm$.
		We conclude that
		\[
		\BarCtr\Omega=\{[\barmu_+],[\barmu_-]\}.\qedhere
		\]
	\end{proof}
	
	The two laws $Q_+$ and $Q_-$ project to the same $\Omega$, yet their unique classical barycenters lie in distinct orbits.
	This dependence on the choice of representatives motivates the joint optimization formulation in \cref{section_a_joint_optimization_formulation}.

	\section{A Joint Optimization Formulation}\label{section_a_joint_optimization_formulation}
	
	To get a closer look at the quotient Wasserstein barycenter, we need to reformulate the original problem as a joint optimization problem on $\calP_2(X)$. 
	The two variables in this formulation are a representative $\mu\in\calP_2(X)$ of the candidate barycenter orbit and a probability measure $Q\in\calP_2(\calP_2(X))$ selecting representatives of the source orbits. 
	We introduce the notation needed for this formulation as it arises.

	\subsection{Joint optimization formulation}\label{subsection_joint_optimization_formulation}
	
	In this subsection, we will establish a lift framework to study the orbit barycenter problem via a joint optimization problem. To give the optimization that we need, let us first introduce some necessary notions as follows.
	We use the same notations as in previous sections.
	
	For a fixed representative $\mu$, we first identify the representatives of a source orbit that attain its quotient distance from $[\mu]$.
	
	\begin{definition}\label{definition_set_of_orbit_minimizer}
		For any given $\mu,\nu\in\calP_2(X)$, we define the set of optimizer in $[\nu]$ with respect to $\mu$ by 
		$$
		\Gamma_{\mu}([\nu]):=\left\{ \eta\in\calP_2(X)\ |\ q(\eta)=[\nu],\ W_2(\mu,\eta)=\calD_2([\mu],[\nu]) \right\}.
		$$
		Equivalently, $\Gamma_{\mu}([\nu])=\{ f_{\#}\nu\ |\ f\in\OptAlg(\mu,\nu) \}$ where $\OptAlg(\mu,\nu):=\{ f\in\calG\ |\ W_2(\mu,f_{\#}\nu)=\calD_2([\mu],[\nu]) \}$.
		We call that every $\eta\in\Gamma_{\mu}([\nu])$ the \textit{optimally aligned representative in $[\nu]$ with respect to the given $\mu$}.
	\end{definition}
	
	\begin{definition}\label{definition_set_of_lifts_of_orbit_measure}
		Let $\Omega\in\calP_2(\calS_2(M))$. We define the \textit{set of lifts of $\Omega$ via the quotient map $q$} by
		$$
		\Lift\Omega:=\left\{ Q\in\calP(\calP_2(X))\ |\ q_{\#}Q=\Omega \right\}\subset\calP(\calP_2(X)).
		$$
		We define the \textit{set of lifts of $\Omega$ with finite $p$-moment} by $\Lift_p\Omega:=\Lift\Omega\cap\calP_p(\calP_2(X))$.
	\end{definition}
	
	We note that for any $\Omega\in\calP_2(\calS_2(X))$, its lift $\Lift\Omega$ is always non-empty, cf. \cref{lemma_non_empty_lift}.
	As a simple example, if $\Omega=\delta_{[\mu]}$ for some $[\mu]\in\calS_2(X)$, then 
	$$
	\Lift\Omega=\{ Q\in\calP(\calP_2(X))\ |\ Q([\mu])=1,\ [\mu]=\calG_{\#}\mu\subset\calP_2(X) \}.
	$$
	
	\begin{definition}\label{definition_selection_map}
		For any given $\mu,\nu\in\calP_2(X)$, we define the \textit{selection map (with respect to $\mu$)} $s_{\mu}:\calS_2(X)\to\calP_2(X)$ by
		$$
		s_{\mu}:[\nu]\mapsto s_{\mu}([\nu])=:\eta_{\mu}\in\Gamma_{\mu}([\nu]).
		$$
	\end{definition}
	
	Before we give other necessary definitions, we will first show some properties of $\Gamma_{\mu}([\nu])$ and $s_{\mu}$.
	
	\begin{lemma}\label{lemma_closed_orbit_minimizer_fiber}
		For any given $\mu,\nu\in\calP_2(X)$, the set $\Gamma_{\mu}([\nu])\subset[\nu]\subset\calP_2(X)$ is non-empty and compact with respect to the $W_2$-metric topology.
	\end{lemma}
	\begin{proof}
		The set of optimally aligned representatives is non-empty.
		This follows from \cref{lemma_important_algebraic_property_of_the_quotient_distance}.
		The compactness follows from \cref{lemma_compact_optimal_alignment}.
	\end{proof}
	
	\begin{definition}\label{definition_graph_of_orbit_minimizer_fiber}
		We define the \textit{graph} of the set-valued map $\Gamma_{\mu}$ by
		\begin{align*}
			\Graph\Gamma_{\mu}& :=\left\{ ([\nu],\eta)\in\calS_2(X)\times\calP_2(X)\ |\ q(\eta)=[\nu],\ W_2(\mu,\eta)=\calD_2([\mu],[\nu]) \right\}\\
			& =\left\{ ([\nu],\eta)\in\calS_2(X)\times\calP_2(X)\ |\ \eta\in\Gamma_{\mu}([\nu]) \right\}.
		\end{align*}
	\end{definition}
	\begin{remark}\label{remark_fiber_description_of_the_set_of_orbit_minimizers}
		For every $[\nu]\in\calS_2(X)$, the set $\Gamma_{\mu}([\nu])$ is precisely the vertical section of $\Graph\Gamma_{\mu}$ above $[\nu]$. A selector of $\Gamma_{\mu}$ is therefore a map $s_{\mu}:\calS_2(X)\to\calP_2(X)$ satisfying $([\nu],s_{\mu}([\nu]))\in\Graph\Gamma_{\mu}$ for every $[\nu]$.
	\end{remark}
	
	\begin{proposition}\label{proposition_closed_graph_of_orbit_minimizer_fiber}
		The graph $\Graph\Gamma_{\mu}$ of $\Gamma_{\mu}$ is a non-empty closed subset of $\calS_2(X)\times\calP_2(X)$ with respect to the product topology.
	\end{proposition}
	\begin{proof}
		The fact that the graph $\Graph\Gamma_{\mu}$ is non-empty straightforwardly follows from \cref{lemma_closed_orbit_minimizer_fiber}. Thus, it suffices to prove that $\Graph\Gamma_{\mu}$ is closed.
		
		In this proof, we use $\calG_{\#}\nu$ to represent an element in $\calS_2(X)$ and $[\nu]\subset\calP_2(X)$ to represent the associated equivalence class in $\calP_2(X)$.
		By defining the following map
		$$
		H:\calS_2(X)\times\calP_2(X)\to\bbR:(\calG_{\#}\nu,\eta)\mapsto H(\calG_{\#}\nu,\eta):=\calD_2(q(\eta),\calG_{\#}\nu)+|W_2(\mu,\eta)-\calD_2(\calG_{\#}\mu,\calG_{\#}\nu)|
		$$
		One can observe that $H$ is the sum of two non-negative continuous functions and attains its minimum $0$ if and only if $\eta\in\Gamma_{\mu}(\calG_{\#}\nu)$. Therefore, we can conclude that
		$$
		\Graph\Gamma_{\mu}=H^{-1}(0),
		$$
		which implies that $\Graph\Gamma_{\mu}$ is closed with respect to the product topology; hence we can conclude the proof.
	\end{proof}
	
	To give our lift formulation of the Wasserstein orbit barycenter problem, we need to define the \textit{optimal lift of $\Omega$ in $\calP(\calP_2(X))$}.
	This require us to consider a map $s_{\mu}:\calS_2(X)\to\calP_2(X)$ determined by $\mu$ such that $(s_{\mu})_{\#}\Omega\in\calP(\calP_2(X))$ and $s_{\mu}$ is a right inverse of the quotient map $q$, i.e., $q\circ s_{\mu}=\Id_{\calS(M)}$ (so that we have $q_{\#}(s_{\mu})_{\#}\Omega=(q\circ s_{\mu})_{\#}\Omega=\Omega\in\calP_2(\calS_2(M))$).
	However, to define $(s_{\mu})_{\#}\Omega$, we need to prove that such a map is Borel, which requires the following theorem.
	The following theorem is usually called the \textit{measurable selection theorem} or \textit{Borel uniformization theorem} depending on the context; we refer readers to \cite[Theorem 6.9.6, Vol.II]{Bogachev2007} and \cite[Chapter 4F, 4F.19]{Moschovakis2009}.
	
	\begin{theorem}\label{theorem_measurable_selection_theorem}
		Let $X,Y$ be two Polish spaces, and $A\subset X\times Y$ be Borel. If its vertical section 
		$$
		A_x:=\{ y\in Y\ |\ (x,y)\in A \}\subset Y
		$$
		is non-empty and $\sigma$-compact for any $x\in X$. Then there exists a \textit{Borel selection map} (or \textit{Borel uniformization}), i.e., a Borel map $s:X\to Y$ such that $\Graph s:=\{(x,s(x))\in X\times Y\ |\ x\in X\}\subset A$.
	\end{theorem}
	
	The following lemma is a crucial technical lemma for our analysis on the properties of the orbit barycenter and the associated joint optimization formulation.
	
	\begin{lemma}\label{lemma_Borel_measurable_selection_of_optimal_lift}
		Let $(X,\sfd)$ be a proper metric space, and $\calG\leq\Isom(X,\sfd)$ a closed subgroup. For any $\mu\in\calP_2(X)$, there exists a Borel map $s_{\mu}:\calS_2(X)\to\calP_2(X):[\nu]\mapsto \eta:=s_{\mu}([\nu])\in\Gamma_{\mu}([\nu])$.
	\end{lemma}
	\begin{proof}
		According to \cref{lemma_closed_orbit_minimizer_fiber,proposition_closed_graph_of_orbit_minimizer_fiber}, we can know that $\Graph\Gamma_{\mu}\subset \calS_2(X)\times\calP_2(X)$ and $\Gamma_{\mu}([\nu])\subset\calP_2(X)$ are \textit{non-empty} and the latter is \textit{compact}, hence it is $\sigma$-compact. 
		Then, by applying \cref{theorem_measurable_selection_theorem}, we can conclude that there exists a Borel selector $s_{\mu}:\calS_2(X)\to\calP_2(X)$.
	\end{proof}
	
	\begin{remark}\label{remark_the_Borel_selector_is_not_unique}
		Currently, we have only shown the Borel measurability of the map $s_{\mu}:\calS_2(X)\to\calP_2(X)$. We do not know if this selector is unique. 
		In general, the Borel selector is not unique, i.e., $\Gamma_{\mu}([\nu])$ is not necessarily a singleton for any $\mu,\nu\in\calP_2(X)$.
	\end{remark}
	
	For a given probability measure $\Omega\in\calP_2(\calS_2(X))$, we can consider it as the push-forward of a certain probability measure $Q\in\calP(\calP_2(X))$ via the quotient map $q$, i.e., $q_{\#}Q=\Omega$. 
	Thus, the notions of \textit{lift of $\Omega$} $\Lift\Omega$ and \textit{optimal lift of $\Omega$ for $\mu$} $\OptLift_{\mu}\Omega$ will help us to transform the barycenter problem on the quotient space to the classical Wasserstein barycenter problem on the usual Wasserstein space. 
	
	Next, we establish the joint optimization formulation via the optimal lift.
	We first consider a joint optimization problem: minimize the following quantity $\scrJ(\mu,Q)$ over the sets $\calP_2(X)$ and $\Lift\Omega$
	\begin{equation}\label{equation_new_formulation_of_orbit_barycenter_energy}
		\scrJ(\mu,Q):=\int_{\calP_2(X)}W_2(\mu,\eta)^2dQ(\eta).
	\end{equation} 
	
	For later use, define the set of lifts that minimize the joint objective with the first variable fixed:
	\begin{equation}\label{equation_definition_mu_optimal_lifts}
		\OptLift_{\mu}\Omega:=\operatorname*{argmin}_{Q\in\Lift\Omega}\scrJ(\mu,Q).
	\end{equation}
	
	\subsection{Properties of the joint optimization formulation}\label{subsection_properties_of_the_joint_optimization_formulation}
	
	Some properties of this optimization problem are formulated as follows.
	
	\begin{lemma}\label{lemma_non_empty_lift}
		For any $\Omega\in\calP_2(\calS_2(X))$, the lift of $\Omega$ is non-empty.
	\end{lemma}
	\begin{proof}
		This is straightforward because for any $\mu\in\calP_2(X)$, the associated selector $s_{\mu}:\calS_2(X)\to\calP_2(X)$ is Borel according to \cref{lemma_Borel_measurable_selection_of_optimal_lift}. 
		Then the well-defined $(s_{\mu})_{\#}\Omega\in\calP(\calP_2(X))\in\Lift\Omega$. Since we have $q\circ s_{\mu}=\Id_{\calS_2(X)}$, there is 
		$$
		q_{\#}(s_{\mu})_{\#}\Omega=(q\circ s_{\mu})_{\#}\Omega=\Omega,
		$$
		which concludes the proof.
	\end{proof}
	
	\begin{lemma}\label{lemma_the_preservation_of_p_moment}
		For any $\Omega\in\calP_2(\calS_2(X))$, a fixed $\mu\in\calP_2(X)$, the lift of $\Omega$ via the Borel selector $s_{\mu}$ has a finite $2$-moment, i.e., $Q_{\mu}:=(s_{\mu})_{\#}\Omega\in\calP_2(\calP_2(X))$.
	\end{lemma}
	\begin{proof}
		Fix any $\mu\in\calP_2(X)$, since $\Omega\in\calP_2(\calS_2(X))$, we have
		\begin{align*}
			\int_{\calP_2(X)}W_2(\mu,\eta)^2dQ(\eta) & = \int_{\calS_2(X)}W_2(\mu,s_{\mu}([\nu]))^2d\Omega([\nu])\\
			& =\int_{\calS_2(X)}\calD_2([\mu],[\nu])^2d\Omega([\nu])<+\infty
		\end{align*}
		since $\Omega\in\calP_2(\calS_2(X))$.
		Hence the proof is complete.
	\end{proof}
	
	The next results indicate the utilization of the Borel selector $s_{\mu}$ in our lift framework.
	
	\begin{lemma}\label{lemma_the_equality_of_optimal_lift}
		For a given $\mu\in\calP_2(X)$ and $\Omega\in\calP_2(\calS_2(X))$, the value of the functional $F_{\Omega}([\mu])$ equals the minimum of $\scrJ(\mu,Q)$ with respect to $Q$ over $\Lift\Omega$, i.e.,
		$$
		F_{\Omega}([\mu])=\min_{Q\in\Lift\Omega}\scrJ(\mu,Q).
		$$
	\end{lemma}
	\begin{proof}
		Recall that $F_{\Omega}([\mu]):=\int_{\calS_2(X)}\calD_2([\mu],[\nu])^2d\Omega([\nu])$, then we can have the following lower bound:
		\begin{align*}
			\scrJ(\mu,Q) & =\int_{\calP_2(X)}W_2(\mu,\nu)^2dQ(\nu)\\
			& \geq \int_{\calP_2(X)} \calD_2([\mu],q(\nu))^2dQ(\nu)\\
			& = \int_{\calS_2(X)} \calD_2([\mu],[\nu])^2d(q_{\#}Q)([\nu])\\
			& = \int_{\calS_2(X)} \calD_2([\mu],[\nu])^2d\Omega([\nu])
		\end{align*}
		where the first inequality follows from the $1$-Lipschitz continuity of $q$, the second equality follows from the fundamental identity of the push-forward of measures (see \cite[Lemma 1.2.5]{Figalli2023} for example), and the third equality follows from the fact that $Q\in\Lift\Omega$.
		
		For the equality, we need to consider some special $Q\in\Lift\Omega$ that attains this lower bound.
		Now we choose $Q:=(s_{\mu})_{\#}\Omega$ where $s_{\mu}$ is the Borel selector we mentioned above. That is, $s_{\mu}:\calS_2(X)\to\calP_2(X),[\mu]\mapsto \eta:=s_{\mu}([\nu])\in\Gamma_{\mu}([\nu])$, selecting the orbit minimizer in $[\nu]$ attaining the quotient distance with respect to $\mu$.
		Since we have seen $s_{\mu}$ is Borel, so $(s_{\mu})_{\#}\Omega$ is well-defined.
		Next, we check that $Q_{\mu}:=(s_{\mu})_{\#}\Omega\in\Lift\Omega$. This is straightforward because $q_{\#}Q_{\mu}=(q\circ s_{\mu})_{\#}\Omega=(\Id_{\calS_2(X)})_{\#}\Omega=\Omega$.
		We have this because $s_{\mu}$ is a right inverse of the quotient map $q$ since $s_{\mu}([\nu])=\eta=f_{\#}\nu\in\Gamma_{\mu}([\nu])$ for some optimal $f\in\calG$. Then it is clear by the definition we have $q(\eta)=q(s_{\mu}([\nu]))=[\nu]$.
		
		For this $Q_{\mu}\in\Lift\Omega$, we have that
		\begin{align*}
			\scrJ(\mu,Q_{\mu}) & = \int_{\calP_2(X)}W_2(\mu,\eta)^2d(s_{\mu})_{\#}\Omega(\eta)\\
			& = \int_{\calS_2(X)} W_2(\mu,s_{\mu}([\nu]))^2d\Omega([\nu])\\
			& = \int_{\calS_2(X)} \calD_2([\mu],[\nu])^2d\Omega([\nu]) =F_{\Omega}([\mu]),
		\end{align*}
		which implies that $\scrJ(\mu,Q_{\mu})=F_{\Omega}([\mu])$, i.e., $F_{\Omega}([\mu])=\min_{Q\in\Lift\Omega}\scrJ(\mu,Q)$. Hence we conclude the proof.
	\end{proof}
	
	Based on the previous observations, we have the following result.
	
	\begin{lemma}\label{lemma_existence_of_minimizer_of_new_formulation}
		The optimization problem \eqref{equation_new_formulation_of_orbit_barycenter_energy} admits at least one minimizer $(\barmu,\bar{Q})$ over $\calP_2(X)\times\Lift\Omega$.
	\end{lemma}
	\begin{proof}
		First, for any fixed $\mu\in\calP_2(X)$ and $Q\in\Lift\Omega$, by the $1$-Lipschitz continuity of $q:\calP_2(X)\to\calS_2(X)$ we have
		$$
		\scrJ(\mu,Q)=\int_{\calP_2(X)}W_2(\mu,\eta)^2dQ(\eta)\geq \int_{\calP_2(X)}\calD_2(q(\mu),q(\eta))^2dQ(\eta)=F_{\Omega}([\mu]).
		$$
		While \cref{lemma_the_equality_of_optimal_lift} above has shown that taking $Q:=Q_{\mu}=(s_{\mu})_{\#}\Omega$ yields the equality.
		Therefore, by \cref{theorem_existence_of_orbit_barycenter}, we can select a $[\barmu]\in\BarCtr\Omega$, an arbitrary representative $\barmu\in[\barmu]$ and $Q_{\barmu}\in\Lift\Omega$, then we have
		$$
		\scrJ(\barmu,Q_{\barmu})=F_{\Omega}([\barmu])\leq F_{\Omega}([\mu])\leq \scrJ(\mu,Q)
		$$
		for any $(\mu,Q)\in\calP_2(X)\times\Lift\Omega$.
		This implies that the pair $(\barmu,Q_{\barmu})$ is a minimizer of \eqref{equation_new_formulation_of_orbit_barycenter_energy}.
	\end{proof}
	
	Before we give the main result of this section, we need to build a characteristic of the optimal lift $Q\in\OptLift_{\mu}\Omega$ for a given $\mu\in\calP_2(X)$ and $\Omega\in\calP_2(\calS_2(X))$.
	We note that $\calP_2(X),\calS_2(X)$ are Polish spaces and hence $\calP_2(\calP_2(X))$ and $\calP_2(\calS_2(X))$ are Polish as well. 
	Thus, it is possible to apply the \textit{disintegration theorem}; see \cite[Chapter 10, Vol.II]{Bogachev2007} and \cite[Theorem 5.3.1]{Ambrosio2008} for details, to get the following result.
	
	\begin{proposition}\label{proposition_characteristic_of_optimal_lift}
		Fix $\mu\in\calP_2(X)$ and $\Omega\in\calP_2(\calS_2(X))$. Let $Q\in\Lift\Omega$, and let $\{Q_{[\nu]}\}_{[\nu]\in\calS_2(X)}$ be a disintegration of $Q$ with respect to $q$ and $\Omega$. That is, for $\Omega$-a.e. $[\nu]\in\calS_2(X)$, there is
		$$
		Q_{[\nu]}(q^{-1}([\nu]))=1
		$$
		and
		$$
		\int_{\calP_2(X)}\Phi(\eta)\,dQ(\eta)=\int_{\calS_2(X)}\int_{\calP_2(X)}\Phi(\eta)\,dQ_{[\nu]}(\eta)\,d\Omega([\nu])
		$$
		for every bounded Borel function $\Phi$. Then
		\begin{equation}\label{equation_disintegration_characterization_optimal_lift}
			Q\in\OptLift_{\mu}\Omega\ \ \iff\ \ Q_{[\nu]}(\Gamma_{\mu}([\nu]))=1\ \operatorname{for}\ \Omega\operatorname{-a.e.}\ [\nu]\in\calS_2(X).
		\end{equation}
	\end{proposition}
	
	\begin{proof}
		To prove the statement, for any $[\nu]\in\calS_2(X)$ and $\eta\in q^{-1}([\nu])$, we first define the non-negative difference
		$$
		\triangle_{\mu}(\eta):=W_2(\mu,\eta)^2-\calD_2(q(\mu),q(\eta))^2.
		$$
		The $1$-Lipschitz continuity of $q$ implies $0\leq\triangle_{\mu}(\eta)\leq W_2(\mu,\eta)^2$.
		Hence for any $Q\in\Lift\Omega$ with $\scrJ(\mu,Q)<+\infty$, there is $\triangle_{\mu}\in L^1(\calP_2(X),Q)$ and $\triangle_{\mu}$ is continuous.
		Thus the continuity of $\triangle_{\mu}$ implies that the set 
		$$
		Z_{\mu}:=\{ \eta\in\calP_2(X)\ |\ \triangle_{\mu}(\eta)=0 \}=\triangle_{\mu}^{-1}(\{0\})\subset\calP_2(X)
		$$
		is a closed subset.
		It is straightforward to observe that 
		$$
		Z_{\mu}\cap q^{-1}([\nu])=\Gamma_{\mu}([\nu])\subset\calP_2(X).
		$$
		Therefore, we have
		\begin{align*}
			Q\in\OptLift_{\mu}\Omega & \iff\ \scrJ(\mu,Q)=F_{\Omega}([\mu])\ \iff\ \int_{\calP_2(X)}\triangle_{\mu}(\eta)dQ(\eta)=0\\
			&\iff\ Q(Z_{\mu})=1
		\end{align*}
		which implies that for a fixed $\mu\in\calP_2(X)$, the optimal lift of $\Omega$ with respect to $\mu$ concretes on $Z_{\mu}$.
		Next, we disintegrate the $Q$ with respect to $\Omega$ as follows:
		$$
		Q=\int_{\calS_2(X)}Q_{[\nu]}d\Omega([\nu]).
		$$
		Since $Q_{[\nu]}(q^{-1}([\nu]))=1$ for $\Omega$-a.e. $[\nu]\in\calS_2(X)$, we have
		$$
		Q(Z_{\mu})=\int_{\calS_2(X)}Q_{[\nu]}(Z_{\mu})d\Omega([\nu])=\int_{\calS_2(X)}Q_{[\nu]}(\Gamma_{\mu}([\nu]))d\Omega([\nu]).
		$$
		Hence we obtained the desired conclusion \eqref{equation_disintegration_characterization_optimal_lift}.
	\end{proof}

	Based on the argument above, one straightforward but crucial observation is formulated as follows.
	\begin{corollary}\label{corollary_Borel_selector_lift_is_optimal}
		For a given $\mu\in\calP_2(X)$ and $\Omega\in\calP_2(\calS_2(X))$, denote the Borel selector by $s_{\mu}$. 
		Then $Q_{\mu}:=(s_{\mu})_{\#}\Omega\in\Lift\Omega$ is an minimizer of $\scrJ(\mu,Q)$ for the fixed $\mu$. 
		Furthermore, this implies that
		$$
		Q_{\mu}\in\OptLift_{\mu}\Omega\subset\Lift_2\Omega\subset\Lift\Omega.
		$$
	\end{corollary}
	\begin{proof}
		The statement $Q_{\mu}\in\OptLift_{\mu}$ follows from \cref{proposition_characteristic_of_optimal_lift} and the definition of selector $s_{\mu}$.
		The first inclusion $\OptLift_{\mu}\subset\Lift_2\Omega$ is straightforward because
		\begin{align*}
			\int_{\calP_2(X)}W_2(\mu,\eta)^2dQ(\eta) & = \int_{\calS_2(X)}\int_{\calP_2(X)}W_2(\mu,\eta)^2dQ_{[\nu]}(\eta)d\Omega([\nu])\\
			& = \int_{\calS_2}\calD_2([\mu],[\nu])^2d\Omega([\nu])<+\infty
		\end{align*}
		since $\Omega\in\calP_2(\calS_2(X))$.
		The last inclusion is trivial hence we conclude the proof.
	\end{proof}
	
	\begin{remark}\label{remark_deterministic_and_stochastic_optimal_lifts}
		A selector lift $(s_{\mu})_{\#}\Omega$ is deterministic in the sense that it chooses one representative from almost every source orbit. 
		In contrast, \cref{proposition_characteristic_of_optimal_lift} allows an optimal lift to use, above each $[\nu]$, a suitable conditional probability measure concentrated on $\Gamma_{\mu}([\nu])$. 
		Such a lift may therefore be stochastic rather than the push-forward of a single selector. This is analogous to the distinction between an optimal transport plan and an optimal transport map.
	\end{remark}
	
	We now obtain the precise equivalence between the original orbit barycenter problem and the joint formulation.
	
	\begin{theorem}\label{theorem_new_formulation_equals_the_original_orbit_barycenter}
		Let $(X,\sfd)$ be a proper metric space, $\calG\leq\Isom(X,\sfd)$ a closed subgroup acting properly on $X$, $\Omega\in\calP_2(\calS_2(X))$. 
		The optimal value of the Wasserstein orbit barycenter problem \eqref{equation_formulation_of_orbit_barycenter_problem} equals the optimal value of the joint optimization problem \eqref{equation_new_formulation_of_orbit_barycenter_energy}. 
		That is
		\begin{equation}\label{equation_equality_of_optimal_values}
			\min_{[\mu]\in\calS_2(X)}F_{\Omega}([\mu])=\min_{\mu\in\calP_2(X),\,Q\in\Lift\Omega}\scrJ(\mu,Q).
		\end{equation}
		More precisely, the solutions of the two problems have the following relation:
		\begin{equation}\label{equation_exact_characterization_joint_minimizers}
			(\mu,Q)\in\operatorname*{argmin}_{\eta\in\calP_2(X),\,R\in\Lift\Omega}\scrJ(\eta,R)
		\end{equation}
		if and only if
		\begin{equation}\label{equation_barycenter_and_optimal_lift_characterization}
			[\mu]\in\BarCtr\Omega\ \ \operatorname{and}\ \ Q\in\OptLift_{\mu}\Omega.
		\end{equation}
		Consequently, every joint minimizing pair projects to an orbit barycenter; conversely, for every $[\barmu]\in\BarCtr\Omega$ and every representative $\barmu\in[\barmu]$, there exists $\overline Q\in\OptLift_{\barmu}\Omega$ such that $(\barmu,\overline Q)$ is a joint minimizing pair.
	\end{theorem}
	
	\begin{proof}
		We first denote the orbit barycenter energy by $E(\Omega):=\min_{[\mu]\in\calS_2(X)}F_{\Omega}([\mu])$ whose existence is guaranteed by \cref{theorem_existence_of_orbit_barycenter}.
		For every feasible pair $(\mu,Q)\in\calP_2(X)\times\Lift\Omega$, \cref{lemma_the_equality_of_optimal_lift} indicates that
		$$
		E(\Omega)\leq F_{\Omega}(q(\mu))\leq \scrJ(\mu,Q).
		$$
		Choose an arbitrary $[\barmu]\in\BarCtr\Omega$, and arbitrary representative $\barmu\in[\barmu]$ with an optimal $\overline{Q}\in\OptLift_{\barmu}\Omega$.
		Then we have
		$$
		\scrJ(\barmu,\overline{Q})=F_{\Omega}([\barmu])=E(\Omega).
		$$
		That is, $(\barmu,\overline{Q})$ attains the minimum value of $F_{\Omega}(\cdot)$ over $\calS_2(X)$.
		
		Next, for any feasible pair $(\mu,Q)$, we have
		$$
		\scrJ(\mu,Q)\geq F_{\Omega}([\mu])\geq F_{\Omega}([\barmu])=E(\Omega)=\scrJ(\barmu,\overline{Q})
		$$
		for any $[\mu]\in\calS_2(X)$.
		This implies that for an orbit barycenter $[\barmu]$ with an arbitrary representative element $\barmu\in[\barmu]$ and an associated $\overline{Q}\in\OptLift_{\barmu}\Omega$ become a joint minimizing pair $(\barmu,\overline{Q})$ for $\scrJ$.
		
		Conversely,for a joint minimizing pair $(\barmu,\overline{Q})$ for $\scrJ$, \cref{lemma_the_equality_of_optimal_lift} indicates that for an arbitrary $\mu\in\calP_2(X)$ and $Q_{\mu}\in\OptLift_{\mu}\Omega$, there is
		\begin{align*}
			F_{\Omega}([\barmu])=\scrJ(\barmu,\overline{Q}) & \leq \scrJ(\mu,Q_{\mu})=F_{\Omega}([\mu]),
		\end{align*}
		which implies that each joint minimizing pair $(\barmu,\overline{Q})$ indicates an orbit barycenter.
		Hence the proof is complete.
	\end{proof}
	
	\begin{remark}\label{remark_nonuniqueness_of_joint_representatives}
		The correspondence in \cref{theorem_new_formulation_equals_the_original_orbit_barycenter} is not generally one-to-one. 
		A single orbit barycenter may be represented by different measures $\barmu\in[\barmu]$, and a fixed representative may admit several deterministic or stochastic optimal lifts. 
		This multiplicity in the joint variables does not by itself imply non-uniqueness of the orbit barycenter, since several joint minimizing pairs may project to the same element of $\calS_2(X)$.
	\end{remark}
	
	As we will see in the following subsection, the analysis of the uniqueness theory is significantly complicated. 
	But one useful corollary can help us to consider the relation between the Wasserstein orbit barycenter and the classical Wasserstein barycenter from the perspective of the joint optimization problem.
	
	\begin{corollary}\label{corollary_minimizing_pair_solves_classical_barycenter_problem}
		Let $(\barmu,\overline{Q})$ be a global minimizing pair over $\calP_2(X)\times\Lift\Omega$ for a certain $\Omega\in\calP_2(\calS_2(X))$. 
		Then $\barmu$ is the classical Wasserstein barycenter of $\overline{Q}$.
	\end{corollary}
	\begin{proof}
		It is not hard to see that for the fixed $\overline{Q}$, for any arbitrary $\mu\in\calP_2(X)$, there is
		\begin{align*}
			\scrJ(\barmu,\overline{Q}) & =\min_{\mu\in\calP_2(X),\ Q\in\Lift\Omega}\int_{\calP_2(X)}W_2(\mu,\nu)^2dQ(\nu)\\
			& \leq \int_{\calP_2(X)}W_2(\mu,\nu)^2d\overline{Q}(\nu)\\
			& = \scrJ(\mu,\overline{Q}),
		\end{align*}
		which implies that $\barmu$ is the classical Wasserstein barycenter of $\overline{Q}$.
	\end{proof}
	
	Denote the set of classical Wasserstein barycenters of a given $Q\in\calP_2(\calP_2(X))$ by $\BarCtr Q$. 
	Combining this with \cref{theorem_new_formulation_equals_the_original_orbit_barycenter} and \cref{corollary_minimizing_pair_solves_classical_barycenter_problem}, we can give a \textit{necessary condition} for the orbit barycenter.
	
	\begin{corollary}\label{corollary_characteristic_of_orbit_barycenter}
		Let $[\barmu]\in\calS_2(X)$ be the orbit barycenter of $\Omega\in\calP_2(\calS_2(X))$. Let $(\barmu,\overline{Q})$ be one associated joint minimizing pair of $\scrJ$. Then there is
		\begin{equation*}
			\barmu\in\BarCtr\overline{Q},\ \ \overline{Q}\in\OptLift_{\barmu}\Omega.
		\end{equation*}
	\end{corollary}
	
	\begin{remark}\label{remark_joint_minimizer_need_not_be_deterministic}
		One technical point worth noting is that, according to \cref{proposition_characteristic_of_optimal_lift,corollary_Borel_selector_lift_is_optimal}, it is clear that for a given $\mu$, the lift of $\Omega$ via the associated Borel selector $s_{\mu}$ is an optimal lift for $\scrJ$.
		A joint minimizing lift $\overline Q$ need not be of the form $(s_{\barmu})_{\#}\Omega$ for a single selector. Nevertheless, every Borel selector $s_{\barmu}$ of $\Gamma_{\barmu}$ produces another optimal lift, and
		$$
		\scrJ(\barmu,\overline Q)=\scrJ\bigl(\barmu,(s_{\barmu})_{\#}\Omega\bigr)=F_{\Omega}([\barmu]).
		$$
		Thus deterministic and stochastic optimal lifts may differ as probability measures while attaining the same value.
	\end{remark}

	\subsection{Source of non-uniqueness}\label{subsection_source_of_non_uniqueness}
	
	Finally, we conclude the section with some observations on the uniqueness of the quotient Wasserstein barycenter.
	We analyze possible sources of non-uniqueness for a general $\Omega\in\calP_2(\calS_2(X))$ by using the joint lift formulation to isolate the mechanisms through which distinct Wasserstein orbit barycenters may arise.
	
	Denote the set of joint minimizers by
	\begin{equation}\label{equation_set_of_joint_minimizers}
		\mathfrak M_{\Omega}:=\operatorname*{argmin}_{\mu\in\calP_2(X),\,Q\in\Lift\Omega}\scrJ(\mu,Q),
	\end{equation}
	and define the set of \emph{globally optimal lifts} by
	\begin{equation}\label{equation_set_of_globally_optimal_lifts}
		\OptLift\Omega:=\left\{Q\in\Lift\Omega\ \middle|\ \text{there exists }\mu\in\calP_2(X)\text{ such that }(\mu,Q)\in\mathfrak M_{\Omega}\right\}.
	\end{equation}
	Notice the distinction between $\OptLift_{\mu}\Omega$, which minimizes over $Q$ for a fixed $\mu$, and $\OptLift\Omega$, which consists of lifts appearing in globally minimizing pairs.
	
	By \cref{theorem_new_formulation_equals_the_original_orbit_barycenter} and \cref{corollary_minimizing_pair_solves_classical_barycenter_problem}, and the definition of the quotient map $q$, we have
	\begin{equation}\label{equation_orbit_barycenters_via_optimal_lifts}
		\BarCtr\Omega=q\left(\bigcup_{Q\in\OptLift\Omega}\BarCtr Q\right).
	\end{equation}
	Indeed, if $[\barmu]\in\BarCtr\Omega$, then there exist a representative $\barmu\in[\barmu]$ and $\overline Q\in\OptLift\Omega$ such that $(\barmu,\overline Q)\in\mathfrak M_{\Omega}$. Hence $\barmu\in\BarCtr\overline Q$.
	
	Conversely, let $Q\in\OptLift\Omega$. By definition, there exists $\mu_0\in\calP_2(X)$ such that $(\mu_0,Q)\in\mathfrak M_{\Omega}$; in particular, $\mu_0\in\BarCtr Q$. If $\mu\in\BarCtr Q$ is any other classical barycenter, then
	$$
	\scrJ(\mu,Q)=\scrJ(\mu_0,Q)=\min_{\eta\in\calP_2(X),\,R\in\Lift\Omega}\scrJ(\eta,R).
	$$
	Thus $(\mu,Q)\in\mathfrak M_{\Omega}$ and $[\mu]\in\BarCtr\Omega$, proving \eqref{equation_orbit_barycenters_via_optimal_lifts}.
	
	Equation \eqref{equation_orbit_barycenters_via_optimal_lifts} reveals two potential mechanisms for non-uniqueness:
	\begin{enumerate}
		\item \emph{Intra-lift multiplicity:} for a fixed $Q\in\OptLift\Omega$, the set $\BarCtr Q$ may contain measures belonging to distinct $\calG$-orbits.
		\item \emph{Inter-lift multiplicity:} distinct globally optimal lifts $Q_1,Q_2\in\OptLift\Omega$ may have classical barycenters belonging to distinct $\calG$-orbits.
	\end{enumerate}
	
	The first mechanism disappears when the source distribution assigns positive mass to absolutely continuous orbits, and the underlying metric measure space $(X,\sfd,\frakm)$ has good transport behavior, cf. \cref{definition_good_transport_behavior} below. 
	Suppose that $\Omega(\calS_{2,ac}(X))>0$ and $\calG$ preserve the reference measure $\frakm$,
	$$
	q^{-1}(\calS_{2,ac}(X))=\calP_{2,ac}(X).
	$$
	Consequently, for every $Q\in\Lift\Omega$,
	\begin{align*}
		Q(\calP_{2,ac}(X))=Q\bigl(q^{-1}(\calS_{2,ac}(X))\bigr)=(q_{\#}Q)(\calS_{2,ac}(X))=\Omega(\calS_{2,ac}(X))>0.
	\end{align*}
	By \cite[Proposition 2.10]{Ma2026}, every such $Q$ has a unique classical Wasserstein barycenter, which we denote by $bc(Q)$. 
	Therefore, \eqref{equation_orbit_barycenters_via_optimal_lifts} reduces to
	\begin{equation}\label{equation_orbit_barycenters_via_bc_map}
		\BarCtr\Omega=\left\{q(bc(Q))\ \middle|\ Q\in\OptLift\Omega\right\}.
	\end{equation}
	The example in \cref{example_non_uniqueness_flat_torus} illustrates the second mechanism.
	Indeed, the two lifts $Q_+$ and $Q_-$ constructed there satisfy
	\[
	\scrJ(\barmu_+,Q_+)=\scrJ(\barmu_-,Q_-)=E(\Omega),
	\]
	so both belong to $\OptLift\Omega$.
	Although every lift of $\Omega$ admits a unique classical Wasserstein barycenter, we have
	\[
	q(bc(Q_+))=[\barmu_+]\neq[\barmu_-]=q(bc(Q_-)).
	\]
	Thus, inter-lift multiplicity alone can lead to non-uniqueness of the quotient Wasserstein barycenter, even for a two-point law supported on orbits of measures with smooth bounded densities.

	\section{Absolute Continuity and Density Bounds}\label{section_absolute_continuity_and_density_bounds}
	
	In this section, we consider a \textit{metric measure space} $(X,\sfd,\frakm)$ equipped with a $\sigma$-finite, locally finite, non-negative and outer regular Radon measure $\frakm:\scrB\to[0,+\infty]$ where $\scrB$ is the Borel algebra of $(X,\sfd)$.
	We further assume that \textit{$\calG$ preserves $\frakm$}, i.e., $g_{\#}\frakm=\frakm$ for any $g\in\calG$.
	To give the analysis on the absolute continuity of orbit barycenter, we need some additional notations.
	\begin{definition}\label{definition_good_transport_behavior}
		We say that a metric measure space $(X,\sfd,\frakm)$ has \textit{good transport behavior} if for any $\mu,\nu\in\calP(X)$, $\mu\ll\frakm$, the optimal transport plan pushing $\mu$ forward to $\nu$ is induced by a map.
	\end{definition}
	With the notion of good transport behavior, denote by $\calP_{ac}(X)$ the set of absolutely continuous measures (with respect to $\frakm$) and $\calP_{p,ac}(X):=\calP_{p}(X)\cap\calP_{ac}(X)$ for any $p\in[1,+\infty)$, we have the following uniqueness result.
	\begin{theorem}[{\cite[Proposition 2.10]{Ma2026}}]\label{theorem_uniqueness_of_classic_Wasserstein_barycenter}
		Let $(X,\sfd,\frakm)$ be a proper metric measure space having good transport behavior.
		If a probability measure $\Omega\in\calP_2(\calP_2(X))$ gives positive mass to $\calP_{2,ac}(X)$, then $\Omega$ admits a unique Wasserstein barycenter in $\calP_2(X)$.
	\end{theorem}
	
	The joint optimization formulation provides a direct route from regularity results for classical Wasserstein barycenters to regularity results for orbit barycenters. 
	More precisely, every orbit barycenter admits a representative, which is the classical Wasserstein barycenter of an optimal lift of the source measure. 
	This allows us to establish absolute continuity without assuming uniqueness of the orbit barycenter. 
	Under a stronger bounded-density assumption, the same argument also yields a quantitative \(L^\infty\)-estimate (on a compact Riemannian manifold).
	
	\subsection{Borel measurability of absolutely continuous orbits}\label{subsection_the_Borel_measurability_of_the_set_of_absolutely_continuous_orbits}
	
	We first establish the measurability of
	$$
	\calS_{2,ac}(X):=\bigl\{[\mu]\in\calS_2(X)\ |\ \mu\ll\frakm\bigr\}=\calP_{2,ac}(X)/\calG_{\#}.
	$$
	This definition is independent of the choice of representative, since every \(g\in\calG\) preserves \(\frakm\).
	Similarly, $\calS_{p,ac}(X)=\calP_{p,ac}(X)/\calG_{\#}$ for any $p\in[1,+\infty)$.
	In particular,
	\begin{equation}\label{equation_preimage_of_Sac}
		q^{-1}\bigl(\calS_{p,ac}(X)\bigr)=\calP_{p,ac}(X).
	\end{equation}
	The Borel measurability of $\calS_{p,ac}(X)$ proved below ensures that the assumption \(\Omega(\calS_{p,ac}(X))>0\) is reasonable and feasible.
	
	\begin{lemma}\label{lemma_Borel_measurability_of_absolutely_continuous_orbits}
		Let \((X,\sfd,\frakm)\) be a proper metric measure space. Then \(\calS_{2,ac}(X)\) is a Borel subset of \((\calS_2(X),\calD_2)\).
	\end{lemma}
	
	\begin{proof}
		The proof is a quotient version of \cite[Lemma 2.12]{Ma2026} (or essentially \cite[Proposition 2.1]{Kim2017}).
		For \(\varepsilon,\delta>0\), define
		$$
		E_{\varepsilon,\delta}:=\left\{[\mu]\in\calS_2(X)\ \middle|\ \begin{array}{l}
			\nu(A)\leq\varepsilon\text{ for every }\nu\in[\mu]\text{ and every}\\
			\text{Borel set }A\subset X\text{ satisfying }\frakm(A)<\delta
		\end{array}\right\}.
		$$
		The defining condition is invariant under the action of \(\calG\). Indeed, if \(\nu=h_{\#}\mu\) for some \(h\in\calG\), then
		$$
		\nu(A)=\mu(h^{-1}(A))\ \ \text{and}\ \ \frakm(h^{-1}(A))=\frakm(A).
		$$
		It is therefore enough to check the condition for one representative of an orbit.
		
		We claim that
		\begin{equation}\label{equation_Sac_countable_representation}
			\calS_{2,ac}(X)=\bigcap_{k\in\bbN_+}\bigcup_{l\in\bbN_+}E_{2^{-k},2^{-l}}.
		\end{equation}
		Suppose first that \([\mu]\in\calS_{2,ac}(X)\), and fix \(\mu\in[\mu]\). For every \(k\in\bbN_+\), the absolute continuity of \(\mu\) with respect to \(\frakm\) gives \(\delta_k>0\) such that
		$$
		\frakm(A)<\delta_k\ \Longrightarrow\ \mu(A)<2^{-k}.
		$$
		Choose \(l\in\bbN_+\) such that \(2^{-l}\leq\delta_k\). The invariance observed above then gives \([\mu]\in E_{2^{-k},2^{-l}}\).
		
		Conversely, suppose that the right-hand side of \eqref{equation_Sac_countable_representation} contains \([\mu]\). Given \(\varepsilon>0\), choose \(k\in\bbN_+\) such that \(2^{-k}<\varepsilon\), and then choose \(l\in\bbN_+\) such that \([\mu]\in E_{2^{-k},2^{-l}}\). For any representative \(\mu\in[\mu]\),
		$$
		\frakm(A)<2^{-l}\ \Longrightarrow\ \mu(A)\leq2^{-k}<\varepsilon.
		$$
		This is the uniform absolute continuity criterion for finite measures, and hence \(\mu\ll\Vol\).
		
		It remains to prove that \(E_{\varepsilon,\delta}\) is closed. Let \([\mu_j]\subset E_{\varepsilon,\delta}\) and suppose that \([\mu_j]\to[\mu]\) with respect to \(\calD_2\). Fix a representative \(\mu\in[\mu]\). 
		The non-emptiness of $\Gamma_{\mu}([\mu_j])$ for each $j\in\bbN_+$ implies that we may therefore choose \(\widetilde\mu_j\in\Gamma_{\mu}([\mu_j])\) to obtain
		$$
		W_2(\widetilde\mu_j,\mu)=\calD_2([\mu_j],[\mu])\longrightarrow0.
		$$
		In particular, \(\widetilde\mu_j\rightharpoonup\mu\) along a subsequence.
		
		Let \(A\subset X\) be Borel with \(\frakm(A)<\delta\). By the outer regularity of \(\frakm\), there exists an open set \(U\supset A\) such that \(\frakm(U)<\delta\). Since \([\mu_j]\in E_{\varepsilon,\delta}\), \(\widetilde\mu_j(U)\leq\varepsilon\) for every \(j\). The criterion of weak convergence. see \cite[Lemma 8.13]{Ambrosio2024} for instance, gives
		$$
		\mu(A)\leq\mu(U)\leq\liminf_{j\to\infty}\widetilde\mu_j(U)\leq\varepsilon.
		$$
		Thus \([\mu]\in E_{\varepsilon,\delta}\), proving that this set is closed in $\calD_2$-metric topology. 
		The representation \eqref{equation_Sac_countable_representation} now shows that\(\calS_{2,ac}(X)\) is Borel since it is the countable intersection and union of closed sets.
	\end{proof}
	
	Finally, in the quotient setting, we need to consider the transformation of the Radon--Nikodym derivative under isometric actions.
	Let us give a standard transformation rule for Radon--Nikodym derivatives.
	
	\begin{lemma}\label{lemma_the_transport_of_Radon_Nikodym_derivative}
		Let \(h:X\to X\) be a measurable bijection with measurable inverse, and let \(\mu\) and \(\nu\) be \(\sigma\)-finite measures on \(X\). If \(\mu\ll\nu\), then \(h_{\#}\mu\ll h_{\#}\nu\) and
		$$
		\frac{d(h_{\#}\mu)}{d(h_{\#}\nu)}=\frac{d\mu}{d\nu}\circ h^{-1}\ \  h_{\#}\nu\text{-a.e.}
		$$
	\end{lemma}
	
	\begin{proof}
		Write \(p=d\mu/d\nu\). The absolute continuity of \(h_{\#}\mu\) with respect to \(h_{\#}\nu\) follows immediately from the definitions and the bijectivity of \(h\). Moreover, for every nonnegative Borel function \(\varphi\),
		\begin{align*}
			\int_X \varphi\,d(h_{\#}\mu) & =\int_X \varphi\circ h\,d\mu=\int_X (\varphi\circ h)p\,d\nu \\
			& =\int_X \varphi\,(p\circ h^{-1})\,d(h_{\#}\nu).
		\end{align*}
		The claimed identity follows from the uniqueness of the Radon-Nikodym derivative; see \cite[Theorem 6.10]{Bercovici2016} for instance.
	\end{proof}

	\subsection{Absolutely continuous orbit barycenters and density bounds}\label{subsection_absolute_continuous_orbit_barycenter_and_its_bounded_density}
	
	In this subsection, we restrict our attention to a Riemannian manifold $(M,g)$ equipped with the Riemannian volume measure $\Vol$.
	We assume that $(M,g)$ is an $n$-dimensional, connected, complete, smooth Riemannian manifold with Ricci curvature bounded below.
	
	An important advantage of the joint optimization formulation is that no uniqueness of the orbit barycenter is required to prove the absolute continuity. 
	For each orbit barycenter, the joint formulation provides an optimal lift whose classical Wasserstein barycenter is a representative of that orbit. Classical uniqueness and regularity may then be applied at the level of this lift.
	
	\begin{theorem}\label{theorem_absolutely_continuity_of_the_orbit_barycenter}
		Let \((M,g)\) be a complete Riemannian manifold with a lower Ricci curvature bound, and \(\calG\leq\Isom(M,g)\) a closed subgroup. 
		If \(\Omega\in\calP_2(\calS_2(M))\) satisfies $\Omega(\calS_{2,ac}(M))>0$, then every orbit barycenter of \(\Omega\) belongs to \(\calS_{2,ac}(M)\).
	\end{theorem}
	
	\begin{proof}
		Fix an arbitrary orbit barycenter \([\bar\mu]\) of \(\Omega\). By the converse part of \cref{theorem_new_formulation_equals_the_original_orbit_barycenter}, there exist a representative \(\bar\mu\in[\bar\mu]\) and a lift \(\overline Q\in\Lift\Omega\) such that \((\bar\mu,\overline Q)\) is a joint minimizer. By \cref{corollary_minimizing_pair_solves_classical_barycenter_problem}, \(\bar\mu\) is a classical Wasserstein barycenter of \(\overline Q\).
		
		Since \(q_{\#}\overline Q=\Omega\), \eqref{equation_preimage_of_Sac} gives
		$$
		\overline Q(\calP_{2,ac}(M))=\overline Q\bigl(q^{-1}(\calS_{2,ac}(M))\bigr)=\Omega(\calS_{2,ac}(M))>0.
		$$
		We may therefore apply \cite[Theorem 5.1]{Ma2026} to conclude that \(\bar\mu\ll\Vol\). 
		Hence \([\bar\mu]\in\calS_{2,ac}(M)\). 
		Since the orbit barycenter is arbitrary, the conclusion holds for every orbit barycenter.
	\end{proof}
	
	For the quantitative density estimate, we also need the family of measures whose densities have a common \(L^\infty\)-bound. 
	Now, we consider a \textit{compact} Riemannian manifold $(M,g)$ instead of a general one studied above.
	For a fixed \(L\in(0,+\infty)\), define
	\begin{equation}\label{equation_the_set_of_L_bounded_probability_densities}
		\calA_L:=\left\{\mu=p\Vol\in\calP(M):\|p\|_{L^\infty(M)}\leq L\right\}\subsetneq\calP_{ac}(M).
	\end{equation}
	
	\begin{lemma}\label{lemma_well_defined_bounded_densities_family}
		For every \(L\in(0,+\infty)\), the set \(\calA_L\) is \(\calG\)-invariant and closed in \(\calP(M)\) with respect to weak convergence, equivalently with respect to \(W_2\). Consequently, $[\calA_L]:=q(\calA_L)$ is a compact, hence Borel, subset of \(\calS(M)\), and
		\begin{equation}\label{equation_preimage_of_quotient_AL_absolute_continuity}
			q^{-1}([\calA_L])=\calA_L.
		\end{equation}
	\end{lemma}
	
	\begin{proof}
		Let \(h\in\calG\) and \(\mu=p\Vol\in\calA_L\). Since \(h_{\#}\Vol=\Vol\), the density of \(h_{\#}\mu\) is \(p\circ h^{-1}\), see \cref{lemma_the_transport_of_Radon_Nikodym_derivative}, and
		$$
		\|p\circ h^{-1}\|_{L^\infty(M)}=\|p\|_{L^\infty(M)}\leq L.
		$$
		Thus \(\calA_L\) is \(\calG\)-invariant.
		
		To prove closedness, let \(\mu_j=p_j\Vol\in\calA_L\) and suppose that \(\mu_j\rightharpoonup\mu\). For every nonnegative \(\varphi\in C(M)=C_b(M)\),
		$$
		\int_M\varphi\,d\mu=\lim_{j\to\infty}\int_M\varphi p_j\,d\Vol\leq L\int_M\varphi\,d\Vol.
		$$
		It follows that $\mu\ll\Vol$ and \(\mu\leq L\Vol\). Hence \(\mu=p\Vol\) for some \(p\in L^\infty(M)\) satisfying \(\|p\|_{L^\infty(M)}\leq L\), so\(\mu\in\calA_L\).
		
		Since \(\calP(M)\) is compact, \(\calA_L\) is compact. Its image under the continuous quotient map \(q\) is therefore compact. Finally, the \(\calG\)-invariance of \(\calA_L\) is precisely the saturation identity \(q^{-1}(q(\calA_L))=\calA_L\).
	\end{proof}
	
	\begin{theorem}\label{theorem_bounded_density_of_orbit_barycenter}
		Let \((M,g)\) be a compact Riemannian manifold, \(\calG\leq\Isom(M,g)\) a closed subgroup. 
		If \(\Omega\in\calP(\calS(M))\) satisfies $\Omega([\calA_L])>0$ for some \(L\in(0,+\infty)\). Then every orbit barycenter \([\bar\mu]\) is absolutely continuous. Moreover, every representative \(\widetilde\mu=\widetilde p\Vol\in[\bar\mu]\) satisfies
		\begin{equation}\label{equation_density_bound_orbit_barycenter}
			\|\widetilde p\|_{L^\infty(M)}\leq\frac{L}{C\,\Omega([\calA_L])^n},
		\end{equation}
		where \(n=\dim M\) and \(C=C(M)>0\) is the geometric constant only depending on $(M,g)$ itself.
	\end{theorem}
	
	\begin{proof}
		Fix an arbitrary orbit barycenter \([\bar\mu]\), and choose a joint minimizing pair \((\bar\mu,\overline Q)\) as in the proof of \cref{theorem_absolutely_continuity_of_the_orbit_barycenter}. From \(q_{\#}\overline Q=\Omega\) and \eqref{equation_preimage_of_quotient_AL_absolute_continuity}, we obtain
		$$
		\overline Q(\calA_L)=\overline Q\bigl(q^{-1}([\calA_L])\bigr)=\Omega([\calA_L])>0.
		$$
		Since \(\bar\mu\) is the classical Wasserstein barycenter of \(\overline Q\), \cite[Theorem 6.2]{Kim2017} yields
		$$
		\bar\mu=\bar p\Vol,\ \ \|\bar p\|_{L^\infty(M)}\leq\frac{L}{C\,\overline Q(\calA_L)^n}=\frac{L}{C\,\Omega([\calA_L])^n}.
		$$
		Finally, if \(\widetilde\mu=h_{\#}\bar\mu\) for some \(h\in\calG\), then \(\widetilde p=\bar p\circ h^{-1}\), see \cref{lemma_the_transport_of_Radon_Nikodym_derivative}, and therefore \(\|\widetilde p\|_{L^\infty(M)}=\|\bar p\|_{L^\infty(M)}\). This proves \eqref{equation_density_bound_orbit_barycenter} for every representative of the orbit.
	\end{proof}
	
	We end the paper with several concluding remarks.
	
	\begin{remark}\label{concluding_remark_Jensen_type_inequality}
		We first note that if the underlying metric measure space is a compact Riemannian manifold $(M,g)$, by adopting the assumptions and arguments in \cite[Section 7]{Kim2017} and the horizontal lift via submetry, one can establish a \textit{Wasserstein-Jensen type inequality} for some suitable $\calG$-invariant functionals at the orbit barycenter.
		For instance, for the entropy functional $\Phi_U$ on $(\calP(M),W_2)$ (and its descent $\overline{\Phi}_U$ on $(\calS(M),\calD_2)$) satisfying \cite[Condition 7.3]{Kim2017} with $V(x)=\log(\Vol(M))$, a normalizing constant, we can easily deduce the following inequality
		\begin{equation}\label{equation_Jensen_type_inequality}
			\overline\Phi_U([\barmu])\leq \int_{\calS(M)}\overline\Phi_U([\mu])\,d\Omega([\mu])-\frac{k}{2}\int_{\calS(M)}\calD_2([\barmu],[\mu])^2\,d\Omega([\mu])
		\end{equation}
		where $k$ is the Ricci curvature lower bound of $(M,g)$.
	\end{remark}
	
	\begin{remark}\label{concluding_remark_joint_optimization_problem}
		As we can see in the formulation \eqref{equation_new_formulation_of_orbit_barycenter_energy}, over the feasible set $\calP_2(X)\times\Lift\Omega$, $\scrJ$ is a well-behaved objective function.
		\begin{enumerate}
			\item The feasible domain $\calP_2(X)\times\Lift\Omega$ is a convex set in the sense of linear interpolation.
			\item For a fixed $\mu\in\calP_2(X)$, $Q\mapsto\scrJ(\mu,Q)$ is linear.
			\item For a fixed $Q\in\Lift\Omega$, $\mu\mapsto\scrJ(\mu,Q)$ is convex in the sense of linear interpolation.
			In some special settings, e.g., Euclidean space or a Riemannian manifold, $\mu\mapsto\scrJ(\mu,Q)$ is strictly convex whenever $Q(\calP_{2,ac}(X))>0$ (however, the object is not jointly convex).
		\end{enumerate}
		These properties, combined with the statements announced in \cref{theorem_consistency_of_orbit_barycenter}, indicate that one may expect to apply some techniques in (convex) optimization and approximation to develop practical algorithms that can solve the quotient Wasserstein barycenter problems efficiently.
	\end{remark}

	\section*{AI-declaration}
	During the preparation of this manuscript, the author used AI tools to check English, search for related literature, and proofread.
	In proofreading, ChatGPT and Claude suggested the following:
	\begin{enumerate}
		\item Theorem 2.2 in \cite{Kramer2022} can be directly applied in our arguments of \cref{lemma_closed_measure_orbits,lemma_compact_optimal_alignment}.
		\item The deduction of \eqref{equation_fixed_orbit_barycenter_representative_convergence} indeed needs \eqref{equation_Omega_ae_convergent_orbit_barycenter_distance}.
		\item There is a similar study, \cite{Van2025} that requires us to clarify the differences between the two papers.
	\end{enumerate}
	All AI-generated suggestions were independently verified by the author, who takes full responsibility for the integrity and accuracy of the content of this manuscript.

	\section*{Acknowledgment}\label{section_acknowledgment}
	The author thanks his PhD supervisor, Prof. Hiroshi Hirai, for helpful comments and suggestions.
	This work is supported by JST SPRING, Grant Number JPMJSP2125; JSPS KAKENHI, Grant Numbers JP24K21315 and JP26H01996.

	\printbibliography
\end{document}